\documentclass[preprint,hidelinks,onefignum,onetabnum,onealgnum]{siamart251216}

\usepackage{amsfonts}
\usepackage{amssymb}
\usepackage{bm}
\usepackage{latexsym}
\usepackage{enumerate}
\usepackage{verbatim}
\usepackage{graphicx}
\usepackage{epstopdf}
\usepackage{diagbox}
\usepackage{adjustbox}
\usepackage{multirow}
\usepackage{rotating}
\usepackage{booktabs}
\usepackage{algorithmic}
\usepackage{subcaption}

\ifpdf
  \DeclareGraphicsExtensions{.eps,.pdf,.png,.jpg}
\else
  \DeclareGraphicsExtensions{.eps}
\fi

\DeclareUnicodeCharacter{FF0C}{,}
\providecommand{\U}[1]{\protect\rule{.1in}{.1in}}
\newcommand{\IR}{{\mathbb{R}}}

\newcommand{\IN}{{\mathbb{N}}}
\newcommand{\BE}{\begin{equation}}
\newcommand{\EE}{\end{equation}}

\def\dfrac{\displaystyle\frac}

\newsiamthm{example}{Example}
\newsiamthm{assumption}{Assumption}
\newsiamremark{remark}{Remark}
\newsiamthm{fact}{Fact}
\crefname{example}{Example}{Examples}
\crefname{assumption}{Assumption}{Assumptions}
\crefname{remark}{Remark}{Remarks}
\crefname{fact}{Fact}{Facts}

\newcommand{\TheTitle}{A global  algorithm for inverse singular value problems}
\newcommand{\TheAuthors}{Carisa Kwok Wai Yu, Jinhua Wang, Weiping Shen, and Chong Li}
\headers{\TheTitle}{\TheAuthors}

\title{{\TheTitle}}

\author{ Carisa Kwok Wai Yu\thanks{Department of Mathematics, Statistics and Insurance, The Hang Seng University of Hong Kong, Shatin, Hong Kong, P. R. China (carisayu@hsu.edu.hk). This author's work was supported in part by the Research Grants Council of the
Hong Kong Special Administrative Region, China [grant UGC/FDS14/P07/22, UGC/FDS14/P05/23,UGC/FDS14/P01/25]}
\and
Jinhua Wang\thanks{Department of Mathematics, Hangzhou Normal University, Hangzhou 311121, P. R. China
 (wangjh@hznu.edu.cn). This author's work was supported in part by the National Natural Science Foundation of China
 (grant 12171131).}
 \and Weiping Shen\thanks{Corresponding author. School of Mathematical Sciences, Zhejiang Normal University,
 Jinhua 321004, P. R. China (shenweiping@zjnu.cn). This author's work was supported in part by the National Natural Science Foundation of China (grant 12071441)}
\and Chong Li\thanks{School of Mathematical Sciences, Zhejiang University, Hangzhou 310058, P. R. China (cli@zju.edu.cn).
This author's work was supported in part by the National Natural Science Foundation of China (grant 12371313).}
}

\ifpdf
\hypersetup{
  pdftitle={Global algorithms for inverse singular value problems},
  pdfauthor={Carisa Kwok Wai Yu, Jinhua Wang, Weiping Shen, and Chong Li}
}
\fi

\begin{document}

\maketitle

\begin{abstract}
Making use of adaptive merit functions developed in this paper, together  with a modified Armijo linear  search technique,   we propose a global  algorithm for solving the inverse singular value problem that avoids singular values decomposition and the computation of singular values at each iteration.  Global quadratic/superlinear  convergence results for the proposed algorithm are established under
the standard nonsingularity assumption on the   Jacobian like matrix at an accumulation.   Numerical experiments
are presented to illustrate the convergence performance of the global algorithm, which significantly outperforms  the method in \cite{bai2012IP}.
\end{abstract}



\section{Introduction}
Let $m$ and $n$ be positive integers such that $m\ge n$.
Let $\{A_{i}\}_{i=0}^{n}$ be  $n+1$ real ${m\times n}$ matrices   and let $ \sigma_{1}^{\ast}\ge\sigma_{2}^{\ast}\ge\cdots\ge\sigma_{n}^{\ast}\ge0$ be $n$  numbers. Consider the following   inverse singular value problem  (ISVP for short): \begin{equation}\label{S}    \mbox{ find a vector  $\mathbf{c}^*\in{\mathbb{R}}^{n}$ such that $\{\sigma_{i}^{\ast}\}_{i=1}^n$ are the singular values of the matrix }
	A(\mathbf{c}^*),
\end{equation}
where
\begin{equation}\label{acestin}
	A(\mathbf{c}):=A_{0}+\sum_{i=1}^{n}c_{i}A_{i} \quad\mbox{for each }  \mathbf{c}:=(c_{1},c_{2},\ldots,c_{n})^T\in{\mathbb{R}}^{n}.
\end{equation}
 ISVP \eqref{S}   was originally proposed by Chu in \cite{chu0} and it is an important class of ISVPs,  which arise in a remarkable variety of applications such as the determination of mass distributions,
orbital mechanics, irrigation theory, computed tomography, circuit theory; see, e.g., \cite{Lebedev, Montano1, Montano2, Politi, Queiro, Saunders, Tropp, Uhlmann, Yuan} and  references therein.

In the present paper, our main focus is on  the issue  of
solving     ISVP \eqref{S} numerically by iterative methods.
Clearly,  solving   ISVP \eqref{S} is equivalently to solving the following nonlinear equation on $\IR^n$:
\begin{equation}\label{equivalent-equation-1}
	f(\mathbf{c}):=(\sigma_{1}(A(\mathbf{c}))-\sigma_{1}^*,\sigma_{2}(A(\mathbf{c}))-\sigma_{2}^*,\cdots,
	\sigma_{n}(A(\mathbf{c}))-\sigma_{n}^*)^T=0,
\end{equation} where
$\{\sigma_{i}(A(\mathbf{c}))\}_{i=1}^{n}$ denote    the singular values of $A(\mathbf{c})$, ordered as follows: \begin{equation}\label{ordering}\sigma_{1}(A(\mathbf{c}))\ge\sigma_{2}(A(\mathbf{c}))
	\ge\cdots\ge\sigma_{n}(A(\mathbf{c}))\ge0.\end{equation}  Note that one of the most natural and important method to solve a nonlinear differentiable   equation on $\IR^n$ is the well-known Newton method. However, as pointed out in \cite{Sun0},    $f(\mathbf{\cdot})$ is  strongly semismooth but not necessary differentiable. In the special  case when the given singular values $\{\sigma_{i}^*\}_{i=1}^{n}$ are positive and distinct, i.e.,
	\begin{equation}\label{dispos}
	\sigma_{1}^{\ast}>\sigma_{2}^{\ast}>\cdots>\sigma_{n}^{\ast}>0,
	\end{equation}   $f(\mathbf{\cdot})$ is differentiable around a solution. In this case, one can use
the classical  Newton method  to   solve \eqref{equivalent-equation-1}. However,
as explained in \cite{shen2}, the Newton method requires a complete singular value decomposition at
each outer iteration, which can be inefficient in practice, especially for large-scale problems.

Clearly (see also \cite{chu0}), solving   ISVP \eqref{S} is equivalent to finding a point in the intersection of the manifolds  ${\cal A}$ and ${\cal M}(\Sigma^*)$, where ${\cal A}:=\{A(\mathbf{c}):\;\; \mathbf{c}\in \mathbb{R}^n\}$ and $${\cal M}(\Sigma^*):=\{P\Sigma^*Q^T:\;\; (P,Q)\in\mathcal{O}(m)\times\mathcal{O}(n) \},$$ with    \begin{equation}\Sigma^*:={\rm diag
	}(\sigma_1^*,\;\sigma_2^*,\;\ldots,\;\sigma_{n}^*)\in\mathbb{R}^{m\times n}\label{sigama}\end{equation}  and  $\mathcal{O}(m)$ being the set of all orthogonal matrices in $\mathbb{R}^{m\times m}$.
Based on this equivalence and  making use of  the Cayley transform, Chu proposed in \cite{chu0} a  Newton-type method  for solving   ISVP \eqref{S} with        positive and distinct singular values，which just requires computing approximate singular vectors instead of  a complete singular value decomposition at each iteration.
Under the classical nonsingularity assumption on the
Jacobian matrix    at a solution, the Newton-type method    converges quadratically (cf. \cite{et}).  An inexact version  of the  Newton-type method (cf. \cite{bai5})  
and an Ulm-like method (cf. \cite{Vong}) (based on the    Newton-type method) for the ISVP
were proposed   under
assumption \eqref{dispos}.  Their convergence properties were also studied therein.
%
%
%
%
Without assumption   \eqref{dispos}, as pointed out  by Chu in \cite{chu0}, the Newton-type method may not be well defined.
Wang  $et\;al.$  extended in  \cite{Wang} the Newton-type method    to suit the general case (i.e., the singular values may be multiple and/or zero) and developed
a new approach (which is quite  different  from those used in \cite{et, bai5, chu0, Vong})    to establish the quadratic  convergence result for the proposed extended Newton-type method.

Note that all the methods mentioned above converge only locally. In this paper, we focus on global algorithms for solving the ISVP. To the best of our knowledge, studies on global algorithms for the ISVP are still very limited in the literature.  Ma $et\;al.$  proposed in  \cite{bai2012IP} a globalized  regularized directional derivative-based Newton method for solving ISVP \eqref{S}.
Instead of \eqref{equivalent-equation-1},  Ma $et\;al.$ considered in  \cite{bai2012IP}  an equivalent  reformulation:
find a solution ${\bf c}^*\in \IR^n$ of the following nonsmooth equation:
\begin{equation}\label{gcdefine}
{\bf g}({\bf c}):=(\varphi_1(A(\mathbf{c}))-\varphi_{1}^*,\varphi_{2}(A(\mathbf{c}))-\varphi_{2}^*,\cdots,\varphi_{n}(A(\mathbf{c}))-\varphi_{n}^*)^T=0,\end{equation}
where $\varphi_j(A(\mathbf{c})):=\sum_{i=1}^j\sigma_{i}(A(\mathbf{c}))$ and $\varphi_j^*:=\sum_{i=1}^j\sigma_{i}^*$ for each $j=1,2,\ldots,n$. By  virtue of  the corresponding results in \cite[Theorem 4.4]{Hiriart1995},    the directional derivatives of ${\bf g}$ have  explicit  forms (see \cite[Proposition 3.2]{bai2012IP} for more details).
Furthermore,
in order to   keep the involved directional derivatives  Newton equation be solvable,  Ma $et\;al.$ reformulated  \eqref{gcdefine}  as
a regularized equation  on $\IR^n$  
	and then proposed  a regularized directional derivative-based Newton method to solve it (see \cite{bai2012IP}): having ${\bf z}^k$, find ${\bf d^k}$ such that
	\begin{equation}\label{regu-meth} {\bf w}({\bf z}^k)+ {\bf w}'({\bf z}^k,{\bf d^k})=0
	\end{equation} (see \cite{bai2012IP} for the definition of ${\bf w}$ which is based on ${\bf g}$) and compute a step size $\alpha_k>0$ by the  directional derivative-based standard   Wolfe line search or the Armijo-like rule, employing  the usual merit function $\omega(\cdot)=\frac12\|{\bf w}(\cdot)\|^2$; then set ${\bf z}^{k+1}={\bf z}^k+\alpha_k{\bf d}_{k}$. Here, ${\bf w}'({\bf z}^k,{\bf d^k})$ is the directional derivative of ${\bf w}$ at $\bf z^k$ in the direction $\bf d^k$. 	The global
	quadratic convergence of the proposed method was also established in \cite[Theorem 4.8]{bai2012IP} under the following assumptions:
		\setlength{\abovedisplayskip}{3pt}
			\setlength{\belowdisplayskip}{3pt}
				\setlength{\abovedisplayshortskip}{2pt}
			\setlength{\belowdisplayshortskip}{2pt}
	\begin{equation*}
		\left\{\begin{array}{l}
			\bullet\;\; \mbox{all  the generalized Jacobians of ${\bf w}$  at an accumulation point are nonsingular}\\ \mbox{ and the accumulation point is a solution};\\
			\bullet\;\; \mbox{ the
				subset $ {\cal D}:= \{{\bf c} \in\IR^n: A({\bf c}) \mbox{ has distinct singular values}\}$ of $\IR^n$ is dense in $\IR^n$};\\
			\bullet\;\; \mbox{ the directional derivative-based Newton equation \eqref{regu-meth} in each iteration of the}\\ \mbox{ method are solvable.}
		\end{array}\right.
	\end{equation*}
	\noindent
	However,  there are some drawbacks appeared in  \cite{bai2012IP}:
	\begin{itemize}
		\item 
			In order to generate  the  directional derivative ${\bf w}'({\bf z}^k,{\bf d^k})$, one has to compute the singular value
			decomposition (SVD for short) of $A({\bf c}^k)$. 
			
			\item 
			In general,
			\eqref{regu-meth} is  nonlinear, being  linear only in the special case when   $A({\bf c}^k)$ has distinct and positive singular values, and it is difficult to solve.   
			
			\item To  choose the step size $\alpha_k$ in \cite[Step 3 of Algorithm I]{bai2012IP}   satisfying the  directional derivative-based standard   Wolfe line search (or in \cite[Step 2 of Algorithm II]{bai2012IP} satisfying the Armijo-like rule), one has to compute the singular values of $A({\bf c}^k+\alpha_k{\bf d}^k)$.
		\end{itemize}
		
	 It is well known that both   SVD and   computations of  singular values  suffer  from a high computational cost and restrict the  applications
		to large-scale problems  (cf. \cite{Halko2011,Onuki2017,Tao2022}  and references therein).
		Furthermore, even if one has the SVD of $A({\bf c}^k)$, ${\bf w}'({\bf c}^k,\cdot)$ is nonlinear in general and  \eqref{regu-meth} is difficult  to be solved.
	Therefore, designing an efficient algorithm that avoids using SVD or computing   singular values  at each iteration
		is important and challenging.
		
	The main purpose of the present paper is to  develop a global algorithm
		to solve the ISVP that  avoids using SVD and computing  singular values at each iteration. Moreover,  unlike  the directional derivative-based Newton equation \eqref{regu-meth}, the equation involved here  is linear and  has an explicit form.
		To this end, we develop adaptive merit functions.   Before presenting  a global algorithm, we first propose an algorithm  to generate the involved  search directions. This algorithm
		is motivated by the ideas of  the extended Newton-type method introduced in \cite{Wang} and the  inexact  Levenberg-Marquardt method for  solving nonlinear least squares  problems (cf. \cite{Dan2002}).
		Then,    we design a global  algorithm for solving the ISVP. Under  standard assumptions,   the global quadratic/superlinear convergence results  are established for the   global algorithm. The main contributions of this paper are summarized as follows:  
		\begin{itemize}
			\item 	Adaptive merit functions are developed (see Section 2) .
			
			\item   By employing adaptive merit functions, together with a modified Armijo linear  search technique, a global  algorithm for solving the ISVP is proposed
			 (see Algorithm 2 in Section 2). This algorithm avoids SVD and singular value
			computations at each iteration. Moreover, at each iteration,  the involved equation is linear
			and admits  an explicit form.
	
			\item
			Any  accumulation point of a  sequence generated by Algorithm 2 is  a stationary point
			of  equation \eqref{ISVP-1}    (see Theorem \ref{prop1-2024} in Section 2).

			\item Global quadratic/superlinear convergence result for Algorithm 2 is established. Specifically,   under
			the standard  nonsingularity assumption on the  Jacobian like matrix at an accumulation point that is a solution of the ISVP, it is proved    that the sequence generated by Algorithm 2 converges   to the accumulation point quadratically/superlinearly  (see Theorem \ref{theorem-2024} in Section 2).

			\item  Under the assumptions   that      $\{\sigma_{i}^{\ast}\}_{i=1}^{n}$ are positive and distinct (i.e., \eqref{dispos} holds) and that 
			the Jacobian like matrix at an accumulation point is nonsingular, it is shown  that the sequence generated by Algorithm 2 converges   to the accumulation point quadratically/superlinearly and  the accumulation point is a solution of the  ISVP (see Corollary  \ref{co22} in Section 2).
			\item Numerical experiments are presented to illustrate the efficiency of the global algorithm.
			
		\end{itemize}
		
		\noindent
		It is worth noting  that the approaches employed in this paper are significantly different from those  in \cite{bai2012IP}.
		Our results
		improve and/or extend the corresponding ones in \cite{bai2012IP} as follows:
		
		\begin{itemize}
	\item 	Our algorithm avoids SVD and   computations of  singular values at each step. Moreover, 
		the involved Jacobian equation is linear and the direction  has an explicit form.   In contrast, the method in \cite{bai2012IP} requires  SVD and   computations of  singular values at each iteration, and has to solve the implicit  nonlinear equation \eqref{regu-meth} which is costly and complex.
		
		\item  Since the involved  equation is linear and the direction admits an explicit
		form, our algorithm is always well-defined. However, the algorithms in \cite{bai2012IP}
		are not guaranteed to be well-defined, because the directional derivative-based Newton equation \eqref{regu-meth}
	 may be unsolvable.
		
		%
		%


		\item    Numerical experiments  show that Algorithm~2 outperforms  \cite[Algorithm~II]{bai2012IP} in terms of CPU time, success rate  and computational cost, especially as the problem scale grows; see numerical results for Example \ref{examp3} in Section 4.
		
			\end{itemize}

		The remainder  of this paper is organized as follows. In Section 2, we present the
		construction of the algorithm and the corresponding convergence results. Section 3
		provides some basic facts, preliminary results, and the proofs of the convergence results.
		Some numerical experiments are  presented in the final section, illustrating the efficiency of the
		proposed global algorithm.
		

		
		
		We end this  section with the following standard notation. In what follows,  let $\IN$ denote the set of all positive integers, and set $\IN^*:=\IN\cup\{0\}$.  As usual, let $\mathbb{R}^n$ and  $\mathbb{R}^{m\times n}$  be the $n$-dimensional Euclidean space and  the set of all real $m\times n$ matrices, respectively.  The sets of all orthogonal matrices and  skew-symmetric  matrices in $\mathbb{R}^{n\times n}$ are denoted by $\mathcal{O}(n)$    and
		${{\mathcal{S}}}(n)$, respectively. Let $\mathbb{I}_n$ be the  identity matrix in  $\mathbb{R}^{n\times n}$, where the subscript   is omitted if no confusion arises.
		We use $\langle\cdot,\cdot\rangle$ to denote the inner product on $\IR^{m\times n}$, which is defined by $$\langle U,V\rangle:={\rm Tr}(U^TV)\quad\mbox{ for each }U,V\in \IR^{m\times n},$$ where ${\rm Tr}(M)$ and $M^T$ denote  the trace and the transpose of a matrix $M$, respectively.  Let $\|\cdot\|$   stand    for the Euclidean vector norm on $\mathbb{R}^n$ or the matrix Frobenius norm on $\IR^{m\times n}$.
		The   matrix $2$-norm on $\mathbb{R}^{m\times n}$ is denoted by $\|\cdot\|_2$.
		Then,
		$
		\|M\|_2\le \|M\|\le\sqrt{n}\;\|M\|_2 $   for all $ M\in\mathbb{R}^{m\times n}.$
		For each ${\bf v}=(v_1,\cdots,v_n)^T\in \mathbb{R}^{ n}$, ${\rm diag}({\bf v}):={\rm diag}(v_1,\cdots,v_n)$ denotes the diagonal
		matrix in $\mathbb{R}^{m\times n}$ with the  diagonal components being $v_1,\cdots,v_n$.   For each $(P,Q)\in{\mathcal{O}}(m)\times{  \mathcal{O}(n)}$, we use $J_{P,Q}$ to denote the Jacobian like    matrix with its components given by
		\begin{equation}\label{Jacob}
			[J_{P,Q}]_{ij}:=(\mathbf{p}_{i})^TA_j\mathbf{q}_{i}, \quad 1\leq i,\;j\leq n,
		\end{equation}
		where $\mathbf{p}_{i}$ and $\mathbf{q}_{i}$ are the $i$th columns of $P$ and $Q$, respectively. Finally, we write $${\cal W}:=\IR^n\times\mathcal{O}(m)\times\mathcal{O}(n).$$

\section{Algorithms and  convergence  results}

As in the introduction section, let $\{A_{i}\}_{i=0}^{n}\subseteq  \mathbb{R}^{m\times n}$, and let 
 $A:\mathbb{R}^{n}\to \mathbb{R}^{m\times n}$ be the linear transformation defined by \eqref{acestin}. By definition, $\mathbf{c}^*$  is a solution of    ISVP \eqref{S} if and only if there exists  $(P^*,Q^*)\in \mathcal{O}(m)\times\mathcal{O}(n)$    such that  $(\mathbf{c}^*,P^*,Q^*)$ is a solution of the following equation on ${\cal W}$:
\begin{equation}\label{ISVP-1}
	\|A(\mathbf{c})-P\Sigma^*Q^T\|=0,
\end{equation} where $\Sigma^*$ is given by \eqref{sigama}.
In the remainder,
we assume, without loss of generality, that $\{\sigma_{i}^{\ast}\}_{i=1}^{n}$ satisfies
\begin{equation*}\label{singuvalue-2024}
	\sigma_{1}^{\ast}=\cdots=\sigma_{s}^{\ast}>\sigma_{s+1}^{\ast}>\cdots>\sigma_{n-t}^{\ast}>\sigma_{n-t+1}^{\ast}=\ldots=\sigma_{n}^{\ast}=0,
\end{equation*}
where $1\le s\le n$ and $0\le t\le n-s$, and set $\boldsymbol{\sigma}^{\ast}:=(\sigma_1^*,\;\sigma_2^*,\;\ldots,\;\sigma_{n}^*)^T$.

\subsection{Constructions of the algorithm}
Our aim in this subsection is to   design a global algorithm for solving problem \eqref{ISVP-1} (and so solving   ISVP \eqref{S}). We begin with a family $\{\Phi_\Omega:\Omega\in\mathcal{W}\}$ of merit functions.
For each $\Omega:=(\mathbf{c},P,Q)\in\mathcal{W}$, the function
$\Phi_\Omega:\IR^n\times\mathcal{S}(m)\times\mathcal{S}(n)\to\IR$ is defined by
\begin{equation}\label{merit-1}
	\Phi_\Omega(\mathbf{d},X,Y):=
	\|A(\mathbf{c}+\mathbf{d})-P(\mathbb{I}+X)\Sigma^*(Q(\mathbb{I}+Y))^T\|
	+2\|\Sigma^*\|_2\bigl(\|X\|^2+\|Y\|^2\bigr)
\end{equation}
for all $(\mathbf{d},X,Y)\in\IR^n\times\mathcal{S}(m)\times\mathcal{S}(n)$.
Clearly, $\Omega^*:=(\mathbf{c}^*,P^*,Q^*)$ is a solution of problem  \eqref{ISVP-1} if and only if $\Phi_{\Omega^*}(0,0,0)=0$.

Note that for any  $\Omega=(\mathbf{c},P,Q) \in{\cal W}$ such that $\Phi_\Omega(0,0,0)\neq0$,
$\Phi_\Omega $ is analytic at $(0,0,0)$ and its  gradient $\nabla \Phi_\Omega(0,0,0):=(\nabla_{  {\mathbf{d}}} \Phi_\Omega(0,0,0),\nabla_{X} \Phi_\Omega(0,0,0),\nabla_{Y} \Phi_\Omega(0,0,0)) $ at $(0,0,0)$
with the partial gradients with respect to $\mathbf{d},X$ and $Y$ are  given respectively by
\begin{equation}\left\{\begin{array}{ll}
		\nabla_{\mathbf{d}} \Phi_\Omega(0,0,0)& =\frac1{\Phi_\Omega(0,0,0)}(a_1,a_2,\cdots,a_n)^T, \\
		\nabla_{X} \Phi_\Omega(0,0,0)& =\frac1{2\Phi_\Omega(0,0,0)}
		\left(\Sigma^*Q^TA({\mathbf{c}})^TP-P^TA({\mathbf{c}})Q \left(\Sigma^*\right)^T\right),\\
		\nabla_{Y} \Phi_\Omega(0,0,0)& =\frac1{2\Phi_\Omega(0,0,0)}\left(\left(\Sigma^*\right)^T  P^TA({\mathbf{c}})Q
		-Q^TA({\mathbf{c}})^TP \Sigma^*\right),
	\end{array}\right.\label{derivativeofpfi} \end{equation}  where     $a_i:=\langle A({\mathbf{c}})-P\Sigma^*Q^T,A_i\rangle$ for each $i=1,\ldots,n$;
see Proposition \ref{prop2} in Section 3. We  say that a point $\Omega^*\in{\cal W}$ is a stationary point of \eqref{ISVP-1} if $0\in\partial\Phi_{\Omega^*}(0,0,0)$, where $\partial\Phi_{\Omega^*}(\cdot)$  is the limiting or Clarke subdifferential. By \eqref{derivativeofpfi}, one checks that $\Omega^*=(\mathbf{c}^*,P^*,Q^*)\in{\cal W}$ is a stationary point of \eqref{ISVP-1} if and only if either $\Phi_{\Omega^*}(0,0,0)=0$, or  the following equalities hold: \begin{equation}\begin{array}{ll}&  \langle A(\mathbf{c}^{*})-P^{*}\Sigma^*(Q^{*})^T,A_i\rangle=0\; \mbox{for all $i=1,\cdots,n$};\\
		&  \Sigma^*(Q^*)^TA(\mathbf{c}^*)^TP^*-(P^*)^TA(\mathbf{c}^*)Q^* \left(\Sigma^*\right)^T =0;\\
		&  \left(\Sigma^*\right)^T (P^*)^TA(\mathbf{c}^*)Q^*
		-(Q^*)^TA(\mathbf{c}^*)^TP^* \Sigma^*=0.\end{array}\label{stationpoit}\end{equation}

Before presenting  a global algorithm, we first propose the  following algorithm  to generate the  search directions. This algorithm
is inspired by the ideas of  the extended Newton-type method introduced in \cite{Wang} and the  inexact  Levenberg-Marquardt method for  solving nonlinear least squares  problems (cf. \cite{Dan2002}).
For all  algorithms,  the following parameters are fixed:
\begin{equation*}\label{parameters}
	\beta\in(1,2],\;\;\;  \mu_1,\;\mu_2,\; \rho\in(0,+\infty) \quad\mbox{and}\quad \xi,\;\eta,\;\nu \in(0,1).
\end{equation*}
\noindent{\bf Algorithm 1 
}
Have $k\in \IN^*$ and   $\Omega_k:=(\mathbf{c}_k,P_k,Q_k)\in {\cal W}$.

\begin{algorithmic}[1]
	\item[1.] Form the  Jacobian like  matrix $J_{P_{k},Q_k}$ (according to \eqref{Jacob})   and the vector $\mathbf{b}_k$
	as follows:
\begin{equation*}\label{jke}
	[J_{P_{k},Q_k}]_{ij}:=(\mathbf{p}^k_i) ^T A_j\mathbf{q}^k_i,\quad
	[\mathbf{b}_k]_{i}:=(\mathbf{p}^k_i) ^T A_0\mathbf{q}^k_i,\quad 1\leq i,\;j\leq n,
\end{equation*} where $
P_{k}=[\mathbf{p}_{1}^{k},\ldots
,\mathbf{p}_{m}^{k}]$ and $Q_{k}=[\mathbf{q}_{1}^{k},\ldots
,\mathbf{q}_{n}^{k}]$.
\item[2.] Set $ \lambda_k:= \mu_1 \|A(\mathbf{c}_k)-P_k\Sigma^*Q_k^T\|^\beta$, and generate  $  \mathbf{d}_k$ by solving approximately the following equation: 
\begin{equation}(J_{P_{k},Q_k}^T J_{P_{k},Q_k} + \lambda_k\mathbb{I})\mathbf{d}_k+J_{P_{k},Q_k}^T(J_{P_{k},Q_k}\mathbf{c}_k-  \boldsymbol{\sigma}^*+\mathbf{b}_k)=0\label{eq-2024-09-06}\end{equation}
such that the residual ${\bf r}_k:=(J_{P_{k},Q_k}^T J_{P_{k},Q_k} + \lambda_k\mathbb{I})\mathbf{d}_k+J_{P_{k},Q_k}^T(J_{P_{k},Q_k}\mathbf{c}_k-  \boldsymbol{\sigma}^*+\mathbf{b}_k)$ satisfies  \begin{equation}  \|{\bf r}_k\|\le \mu_2 \|A(\mathbf{c}_k)-P_k\Sigma^*Q_k^T\|^\beta. \label{eq-2024-09-12}\end{equation}

\item[3.] Form     the matrix $W_k:=P^T_kA(\mathbf{c}_{k}+\mathbf{d}_{k})Q_k$.

\item[4.] Calculate the skew-symmetric matrices $X_k$ and $Y_{k}$ by 
$$
\begin{array}{lll}
	\quad [X_k]_{ij}=0,\quad 1\le i, j\le s \quad {\mbox{or}} \quad n-t+1\leq i,\;j\leq m, \\[8pt]
	\quad  [X_k]_{ij}=-[X_k]_{ji}=\dfrac{\sigma_i^*[W_k]_{ji}+\sigma_j^*[W_k]_{ij}}{(\sigma_j^*)^2-(\sigma_i^*)^2}, \quad 1\le j\le n-t,\; s+1\le i\le n-t, \; j<i,\\[8pt]
	\quad [X_k]_{ij}=-[X_k]_{ji}=\dfrac{[W_k]_{ij}}{\sigma_j^*}, \quad 1\leq j\leq n-t< i\leq m,\\[8pt]
		\quad [Y_k]_{ij}=-[Y_k]_{ji}=-\dfrac{[W_k]_{ij}}{\sigma_i^*},\quad 1\le j<i\le s,\\[8pt]
		\quad
		[Y_k]_{ij}=-[Y_k]_{ji}=\dfrac{\sigma_i^*[W_k]_{ij}+\sigma_j^*[W_k]_{ji}}{(\sigma_j^*)^2-(\sigma_i^*)^2}, \quad 1\le j\le n-t, \;
		s+1\le i\le n-t, \; j<i, \\[8pt]
		\quad  [Y_k]_{ij}=-[Y_k]_{ji}= \dfrac{[W_k]_{ji}}{\sigma_j^*},\; 1\le j\le n-t< i\le n,\\[8pt]
		\quad  [Y_k]_{ij}=0, \quad n-t+1\leq i,\;j\leq n.
	\end{array}
	$$
 \end{algorithmic}

Now we are ready to present  a   global  algorithm  for   solving problem \eqref{ISVP-1}.

\noindent{\bf Algorithm 2  (Global     algorithm)}\\
\noindent{}Initialization: Choose    initial points  $\mathbf{c}_{0}\in\mathbb{R}^{ n}$,
$P_0:=[\mathbf{p}_{1}^{0},\ldots
,\mathbf{p}_{m}^{0}]\in \mathcal{O}(m)$ and $Q_0:=[\mathbf{q}_{1}^{0},\ldots
,\mathbf{q}_{n}^{0}]\in\mathcal{O}(n)$. Set $k:=0$.

\begin{algorithmic}[1]
	\item[1.] Set $\Omega_k:=(\mathbf{c}_k,P_k,Q_k)$. If $\Phi_{\Omega_k}(0,0,0)=0$, then stop.
	\item[2.]  Generate a direction $  ({\bf d}_{k},   X_k, Y_k)$ by Algorithm 1. 
	\item[3.] If  \begin{equation} \mbox{ $\|X_k\|\le1$, $\|Y_k\|\le1$ and }  \Phi_{\Omega_k}(\mathbf{d}_{k},X_k,Y_k)  \le\xi \Phi_{\Omega_k}(0,0,0),\label{condition} \end{equation} then   go to Step 6. 
    \item[4.]    If   $$\langle \nabla\Phi_{\Omega_k}(0,0,0),(\mathbf{d}_k,X_k,Y_k)\rangle> -\rho \|\nabla\Phi_{\Omega_k}(0,0,0)\|^2,$$
	then set $(\mathbf{d}_{k},X_k,Y_k):=- {\nabla \Phi_{\Omega_k}(0,0,0)}$.
	\item[5.]   Select the step size $\alpha_k$ by the modified Armijo rule:    
\begin{equation}\label{armijo}
	\alpha_k:=\max_{i=0,1,\ldots} \left\{\nu^i:\quad
	\begin{array}{@{}l}
		\nu^i\|X_k\|\le1,\ \nu^i\|Y_k\|\le1 \text{ and}\\[2pt]
		\begin{aligned}
			\Phi_{\Omega_k}(\nu^i(\mathbf{d}_{k},X_k,Y_k))
			&\le \Phi_{\Omega_k}(0,0,0)+\\
			&\quad  \eta\,\nu^i
			\langle \nabla\Phi_{\Omega_k}(0,0,0),(\mathbf{d}_k,X_k,Y_k)\rangle
		\end{aligned}
	\end{array}\right\}.
\end{equation}
	Set $(\mathbf{d}_{k},X_k,Y_k):=\alpha_k(\mathbf{d}_k,X_k,Y_k)$.
	\item[6.] Set $\mathbf{c}_{k+1}:=\mathbf{c}_{k}+  \mathbf{d}_{k}$ and  generate the orthogonal matrices
	$
	P_{k+1}$ 
	and $Q_{k+1}$ 
	by the Cayley transform used in \cite{chu0}, that is, by solving
	\begin{equation*}\label{ukvkdf}
		P_{k+1}\Big(\mathbb{I}-\frac12 X_{k}\Big)=P_{k}\Big(\mathbb{I}+\frac12 X_{k}\Big)\quad\mbox{ and }\quad Q_{k+1}\Big(\mathbb{I}-\frac12 Y_{k}\Big)=Q_{k}\Big(\mathbb{I}+\frac12 Y_{k}\Big).
	\end{equation*} 
	\item[7.] Update $k:= k+1$. Go back to Step 1.
\end{algorithmic}

The following proposition shows that  the  step size $\alpha_k$ given by \eqref{armijo} in Algorithm 2 is well-defined. This, in particular, implies that Algorithm 2 is well-defined.
\begin{proposition}\label{prop-armijo2}
	Let    $  \Omega=(\mathbf{c},P,Q)\in{\cal W}$ be such that $\Phi_{\Omega}(0,0,0)\neq0$. Then, for any  $ (\mathbf{d}, X,Y)\in\IR^n\times\mathcal{S}(m)\times\mathcal{S}(n)$ satisfying
	$\langle  \nabla\Phi_{\Omega}(0,0,0),(\mathbf{d}, X,Y)\rangle<0$, 
	there exists $\bar t\in(0,+\infty)$ such that
	\begin{equation}\label{GDA-2-A-2024-10-29-11-10}   \Phi_{\Omega}(t(\mathbf{d},X,Y))
		\le  \Phi_{\Omega}(0,0,0) + \eta  t \langle  \nabla\Phi_{\Omega}(0,0,0),(\mathbf{d}, X,Y)\rangle\quad\mbox{ for each $t\in(0,\bar t)$}.\end{equation}
\end{proposition}

\begin{proof}   
	Let   $ (\mathbf{d}, X,Y)\in\IR^n\times\mathcal{S}(m)\times\mathcal{S}(n)$ be such that
	$\langle  \nabla\Phi_{\Omega}(0,0,0),(\mathbf{d}, X,Y)\rangle<0$.
	By assumption,    $\Phi_{\Omega}$ is analytic at $(0,0,0)$. Then we have
	\begin{equation}\label{GDA-2-A-2024-10-29-11-11}   \Phi_{\Omega}(t(\mathbf{d}, X,Y))
		= \Phi_{\Omega}(0,0,0) +   t(\langle  \nabla\Phi_{\Omega}(0,0,0),(\mathbf{d}, X,Y)\rangle+O(t)). \end{equation} 
	Now choose  a positive number $\bar t$ small enough such that $$(1-\eta)\langle  \nabla\Phi_{\Omega}(\mathbf{c},0,0),(\mathbf{d}, X,Y)\rangle+O(t)<0\quad\mbox{ for each }t\in(0,\bar t) $$ (noting that  $\eta\in(0,1)$ and $ \langle  \nabla\Phi_{\Omega}(\mathbf{c},0,0),(\mathbf{d}, X,Y)\rangle<0$).
	This, together with \eqref{GDA-2-A-2024-10-29-11-11}, implies that $\bar t$ is as desired to satify  \eqref{GDA-2-A-2024-10-29-11-10}, and the proof is complete.
\end{proof}

\subsection{Convergence  results}
Let $\Lambda $ be the  solution set of  problem \eqref{ISVP-1}, that is,
\begin{equation}
	\Lambda:=\{({\bf c}^*,P^*,\;Q^*)\in{\cal W}: \;  \|A(\mathbf{c}^*)-P^*\Sigma^*(Q^*)^T\|=0\}=\{\Omega^*\in{\cal W}: \; \Phi_{\Omega^*}(0,0,0)=0 \}.\label{set-euqt-2024}\end{equation}
Thus, the    solution set $S^*$ of   ISVP \eqref{S} is  formulated as
$$S^*=\{{\bf c}^*\in\IR^n:\,\exists (P^*,Q^*)\in \mathcal{O}(m)\times\mathcal{O}(n)\mbox{ such that }({\bf c}^*,P^*,\;Q^*)\in{\Lambda}  \}.$$
Below, we present convergence results for  Algorithm 2.  In particular,
Theorem \ref{prop1-2024} shows that
any  accumulation point of   Algorithm 2 is  a stationary point
of problem \eqref{ISVP-1}, while Theorem \ref{theorem-2024}  establishes global quadratic/superlinear convergence results for Algorithm 2.

\begin{theorem}\label{prop1-2024}
Let   $\{({\bf c}_k, P_k,Q_k)\}$   be a sequence generated by Algorithm 2. Then any
accumulation point of $\{(\mathbf{c}_{k},P_k,Q_k)\}$ is a stationary point of problem \eqref{ISVP-1}.
\end{theorem}


\begin{theorem}\label{theorem-2024}
Let $\{(\mathbf{c}_k,P_k,Q_k)\}$   be a sequence generated by Algorithm 2. Suppose that there exists an accumulation point $ (\mathbf{c}^{*},P^*,Q^*)\in\Lambda$    of  $\{(\mathbf{c}_k,P_k,Q_k)\}$ such that  $J_{P^*,Q^*} $ is nonsingular. Then the sequence $\{(\mathbf{c}_k,P_k,Q_k)\}$  converges   to   $(\mathbf{c}^{\ast},P^*,Q^*)  $  at order $\beta$ {\rm (}in quotient{\rm )}. Consequently, $\{ \mathbf{c}_{k}\}$ converges to  the  solution $\mathbf{c}^{\ast}$ of ISVP \eqref{S} at order $\beta$ {\rm (}in root{\rm )}.
\end{theorem}

The following corollary shows that  the assumption       $ (\mathbf{c}^{*},P^*,Q^*)\in\Lambda$  in Theorem \ref{theorem-2024} can be removed if $\{\sigma_{i}^{\ast}\}_{i=1}^{n}$ are positive and distinct.

\begin{corollary}\label{co22}
Suppose that $\{\sigma_{i}^{\ast}\}_{i=1}^{n}$ are positive and distinct.
Let $\{(\mathbf{c}_k, P_k,Q_k)\}$   be a sequence generated by Algorithm 2. Suppose that there exists an accumulation point $ (\mathbf{c}^{*},P^*,Q^*)$    of  $\{(\mathbf{c}_k,P_k,Q_k)\}$ such that  $J_{P^*,Q^*} $ is nonsingular.  Then,   $ (\mathbf{c}^{*},P^*,Q^*)\in\Lambda $,  and the conclusions of Theorem \ref{theorem-2024} hold.
\end{corollary}

\section{Proofs of convergence  results}
Recall that $A(\cdot)$ is defined by \eqref{acestin} and that,    for each  $\mathbf{c}\in{\mathbb{R}}^{n}$, $\{\sigma_{i}(A(\mathbf{c}))\}_{i=1}^{n}$  is  the set of   singular values of $A(\mathbf{c})$
 ordered as in \eqref{ordering}.  Then, one has 
\begin{equation}\label{lipschitz}
	\|A({\bf c})-A({\bf c'})\|\le L\|{\bf c}-{\bf c'}\|\quad\mbox{for any }  \mathbf{c}, \mathbf{c'}\in{\mathbb{R}}^{n}.
\end{equation}
where   $L:=\sqrt{\Sigma_{i=1}^n\|A_i\|^2}.$ Fix  $  \mathbf{c}\in{\mathbb{R}}^{n}$. Let
$$\Sigma(\mathbf{c}):={\rm diag}(\sigma_1(A(\mathbf{c})),\;\ldots,\;\sigma_n(A(\mathbf{c})))\in{\mathbb{R}}^{m\times n}, $$
and let \(\Xi(\mathbf{c})\) denote the set of all orthogonal matrix pairs \((P,Q)\) in the SVD of \(A(\mathbf{c})\), that is,
\begin{equation*}\Xi(\mathbf{c}):=\{(P,Q)\in\mathcal{O}(m)\times\mathcal{O}(n):\;\;A(\mathbf{c})=P  \Sigma(\mathbf{c}) Q^T\}.\end{equation*}
In particular, $\Sigma(\mathbf{c^*})=\Sigma^*$ for each $\mathbf{c^*}\in S^*$.
Define the distance function associated with $\Xi({\bf c})$ by
\begin{equation*}
	{\rm d}_{\Xi({\bf c} )}(U,V):=\inf_{(P, Q)\in\Xi({\bf c})}\{\|P-U\|+\|Q-V\|\} \quad{\rm for\; each}\quad (U,V)\in{\mathcal{O}}(m)\times{  \mathcal{O}(n)}.
\end{equation*}

\subsection{Basic facts and preliminary results}

We begin with
the Cayley transform operator  
$\Gamma{(\cdot)}: \mathcal{S}(m)\to \mathcal{O}(m)$, which is defined       by
\begin{equation*}\label{Psi}
	\Gamma(X):=\Big(\mathbb{I}+\frac12X\Big)\Big(\mathbb{I}-\frac12X\Big)^{-1}  \quad \mbox{ for each } X\in \mathcal{S}(m).
\end{equation*} 
The following lemma presents some useful properties of the Cayley transform operator $\Gamma{(\cdot)}$; these properties follow directly from the definition and elementary calculations, and the proof is therefore omitted.
Recall that $e^X:=\sum_{k=0}^\infty\frac{X^k}{k!}$ for each $X\in  \mathcal{S}(m) $.

%

\begin{lemma}\label{pro-2025-1}
	Let    $  (\mathbf{c},P,Q) \in{\cal W}$, and let $  (X,Y)\in \mathcal{S}(m)\times\mathcal{S}(n)$ be such that   $\|X\|\le1$ and $\|Y\|\le1$. Then the following inequalities hold:
\begin{gather}
	\|X\|\le 4\|\mathbb{I}-e^X\|,\qquad
	\|\mathbb{I}-\Gamma(X)\|\le 2\|X\|,\qquad
	\|\mathbb{I}+X-\Gamma(X)\|\le\|X\|^2, \label{ineq-2-wa1}\\
	\begin{split}
		&\Bigl|\, \|A(\mathbf{c})-P\Gamma(X)\Sigma^*(Q\Gamma(Y))^T\| -\ \|A(\mathbf{c})-P(\mathbb{I}+X)\Sigma^*(Q(\mathbb{I}+Y))^T\| \,\Bigr|\\
		&\le 2\|\Sigma^*\|_2\bigl(\|X\|^2+\|Y\|^2\bigr).
	\end{split} \label{ineq-2025-03}
\end{gather}

\end{lemma}

The following proposition provides the   analytic formula  for the gradient  $   \nabla\Phi_\Omega$ of  $  \Phi_\Omega$ at $(0,0,0)$.

\begin{proposition}\label{prop2}
	Let $\Omega=({\mathbf{c}},P,Q)\in  {\cal W}$   be such   that $\Phi_\Omega(0,0,0)\neq0$. Then
	$$   \nabla\Phi_\Omega(0,0,0)=( \nabla_{\mathbf{d}} \Phi_\Omega(0,0,0), \nabla_{X} \Phi_\Omega(0,0,0), \nabla_{Y} \Phi_\Omega(0,0,0))$$ with the partial gradients $\nabla_{\mathbf{d}} \Phi_\Omega(0,0,0)$, $\nabla_{X} \Phi_\Omega(0,0,0)$ and $ \nabla_{Y} \Phi_\Omega(0,0,0)$ given by \eqref{derivativeofpfi}.
\end{proposition}
\begin{proof} For simplicity, we set  ${\bf a}:=(a_1,a_2,\ldots,a_n)^T\in\IR^n$ with  $a_i:=\langle A({\mathbf{c}})-P\Sigma^*Q^T,A_i\rangle$ for each $i=1,\cdots,n$.
	Since $\Phi_\Omega$ is analytic at $(0,0,0)$, by the definition of the directional derivative, one checks via elementary calculation  that,  for each $\mathbf{s}\in \IR^n$ and each $S\in\mathcal{S}(m)$,
	$$\begin{array}{ll}\Phi_\Omega(0,0,0)\langle\nabla_{\mathbf{d}} \Phi_\Omega(0,0,0),\mathbf{s}\rangle = \langle A({\mathbf{c}})-P\Sigma^*Q^T,A(\mathbf{s})-A_0 \rangle = \langle\mathbf{a},\mathbf{s}\rangle,\end{array}$$
	and
	$$\begin{array}{ll}\Phi_\Omega(0,0,0)\langle\nabla_{X} \Phi_\Omega(0,0,0),S\rangle  &=- \langle A({\mathbf{c}})-P\Sigma^*Q^T,PS\Sigma^*Q^T \rangle\\ &=-\langle P^TA({\mathbf{c}})Q\left(\Sigma^*\right)^T-\Sigma^*\left(\Sigma^*\right)^T,S\rangle\\
		&= \frac12\langle -P^TA({\mathbf{c}})Q\left(\Sigma^*\right)^T
		+(P^TA({\mathbf{c}})Q\left(\Sigma^*\right)^T)^T, S\rangle,
	\end{array}$$ (noting that $\langle C,D\rangle=\langle\frac{C-C^T}2,D\rangle$ for any $C\in R^{m\times m},D\in\mathcal{S}(m)$).
	Similarly, one checks that for each $H\in\mathcal{S}(n)$,
	$$\Phi_\Omega(0,0,0)\langle\nabla_{Y} \Phi_\Omega(0,0,0),H\rangle= \frac12\langle  \left(\Sigma^*\right)^TP^TA({\mathbf{c}})Q
	-Q^TA({\mathbf{c}})^TP \Sigma^*, H\rangle.$$
	Consequently, \eqref{derivativeofpfi}   holds because $\mathbf{s}\in \IR^n, S\in\mathcal{S}(m)$ and  $H\in\mathcal{S}(n)$ are  arbitrary.
	The proof is complete.
\end{proof}

Recall that $\Lambda $ is the   solution set of  problem \eqref{ISVP-1}  (see \eqref{set-euqt-2024}). Thus, in terms of $\Xi(\mathbf{c}^*)$,
$\Lambda $ can be reformulated as
$$
\Lambda =\{({\bf c}^*,P^*,\;Q^*)\in{\cal W}\;: \;\mbox{ $\mathbf{c}^*\in S^*$ and $ (P^*,Q^*)\in \Xi(\mathbf{c}^*)$}\}.$$
By definition, any point $(\mathbf{c}^*,P^*,Q^*)\in \Lambda $ is a stationary point of problem \eqref{ISVP-1}.
A partial converse of this assertion is given in the following proposition.

\begin{proposition}\label{prop4} Suppose that  $\{\sigma_{i}^{\ast}\}_{i=1}^{n}$ are positive and distinct, and that $(\mathbf{c}^*,P^*,Q^*)$ is   a stationary point of \eqref{ISVP-1}.
Then,  $ (P^*)^TA(\mathbf{c}^*)Q^* ={\rm diag}(\boldsymbol{\sigma})\in\IR^{m\times n}$  
for some $\boldsymbol{\sigma}\in\IR^{n} $;
furthermore, if $J_{P^*,Q^*} $ is nonsingular, then  $(\mathbf{c}^*,P^*,Q^*)\in \Lambda$.
\end{proposition}
\begin{proof} Let
$\Omega^*:=(\mathbf{c}^*,P^*,Q^*)$. Without loss of generality, we assume that  $\Phi_{\Omega^*}(0,0,0)\neq0$. 
Write the matrices $(P^*)^TA(\mathbf{c}^*)Q^*$ and $ \Sigma^*$ in block forms  as $$ (P^*)^TA(\mathbf{c}^*)Q^*=\left(\begin{array}{l} C_1\\
C_2\end{array}\right)\quad\mbox{ and }\quad \Sigma^*=\left(\begin{array}{l} \Sigma^*_1\\
0\end{array}\right) $$ with $C_1:=(c_{ij})_{n\times n}\in \mathbb{R}^{n\times n}$, $C_2\in \mathbb{R}^{(m-n)\times n}$ and $\Sigma^*_1\in \mathbb{R}^{n\times n}$. Then,    the last two equalities in \eqref{stationpoit} are reduced to
\begin{equation*}   C_1\Sigma^*_1
=\Sigma^*_1C_1^T, \;
\Sigma^*_1C_1=
C_1^T \Sigma^*_1 \;\mbox{ and }\
C_2\Sigma^*_1=0,\label{stationpoit-2-510}\end{equation*} where the first two equalities,  in term of components of the matrices, implies that
$c_{ij}=0$ for each $ 1\le i, j \le n $ and $i\neq j$  (because     $\{\sigma_{i}^{\ast}\}_{i=1}^{n}$ are positive and distinct by assumption), while the last equality implies that $C_2=0$ (because $ \Sigma^*_1$ is nonsingular). Consequently, 
\begin{equation}   (P^*)^TA(\mathbf{c}^*)Q^* ={\rm diag}(\boldsymbol{\sigma})\in\IR^{m\times n}  \label{stationpoit-3}\end{equation}
for some $\boldsymbol{\sigma}:=(\sigma_1,\sigma_2,\cdots,\sigma_n)^T\in\IR^{n} $.  Assume that $J_{P^*,Q^*} $ is nonsingular, i.e., $J_{P^*,Q^*}^{-1}$ exists.  From the first equality in \eqref{stationpoit}, it follows that  $$\langle (P^*)^TA({\mathbf{c}}^*)Q^*-\Sigma^*, (P^*)^T A_jQ^* \rangle=0\;\;\;\mbox{for each $j=1,\cdots,n$.} $$ Combining  this with \eqref{stationpoit-3} yields 
\begin{equation*} \sum_{i=1}^n({\bf p}_i^*)^TA_j{\bf q}_i^*(\sigma_i-\sigma_{i}^{\ast})=0  \;\;\;\mbox{for each $j=1,\cdots,n$.} \label{stationpoit-4-610}\end{equation*}
where $\mathbf{p}_{i}^*$, $\mathbf{q}_{i}^*$ are the $i$th columns of $P^*$ and $Q^*$, respectively. Thus, by the definition of $J_{P^*,Q^*}$, one sees that
$ J_{P^*,Q^*}^T(\boldsymbol{\sigma}-\boldsymbol{\sigma}^*)=0 $ and so $\boldsymbol{\sigma}=\boldsymbol{\sigma}^*$
because    $J_{P^*,Q^*}^{-1}$ exists.
Hence, it follows from  \eqref{stationpoit-3}  that   $(\mathbf{c}^*,P^*,Q^*)\in \Lambda$.
The proof is complete.
\end{proof}


In the following lemma,
assertion (i)  (see \cite[Lemma 3.2]{Wang2023}) describes the perturbation properties of the Jacobian like matrix  defined in \eqref{Jacob};  assertion (ii)
presents an error bound result on the SVD of matrices, which is a direct consequence of  \cite[Fact 7]{ZiruiZhou} (see also \cite[Proposition 7]{Ding}); and assertion (iii)
is known in \cite[Proposition 3.1]{Wang2023}.

\begin{lemma}\label{addle}  Let $\alpha\in(0,+\infty)$, $\mathbf{c}^* \in S^* $, and let $(\bar{P},\bar{Q})\in{\mathcal{O}}(m)\times{  \mathcal{O}(n)}$.

{\rm (i)}
If   $J_{\bar{P},\bar{Q}}$ is nonsingular, then for any $({P},{Q})\in{\mathcal{O}}(m)\times{\mathcal{O}}(n)$ satisfying \[
n\,\|J_{\bar{P},\bar{Q}}^{-1}\|\,\max_j\|A_j\|
\bigl(\|P-\bar{P}\|+\|Q-\bar{Q}\|\bigr)<1,
\]
$J_{ P, Q}$  is nonsingular  and
$$
\|J_{ P, Q}^{-1}\|\le\frac{\|J_{\bar{P},\bar{Q}}^{-1}\|}{1-  n \|J_{\bar{P},\bar{Q}}^{-1}\|\max\limits_j \| A_{j}\|(\| P-\bar{P}\|+\| Q-\bar{Q}\|)}.
$$

{\rm (ii)} There exist    $r_1,\;\gamma_1\in(0,+\infty)$  such that, for any
$(P, Q)\in\mathcal{O}(m)\times\mathcal{O}(n)$ satisfying $\|A({\bf c}^*)-P\Sigma^\ast Q^T\|\le r_1$, the following inequality holds for some  $({P}^*,{Q}^*)\in\Xi({\bf c}^*)$:
\begin{equation*}
\|{P}- {P}^*\|+\|{Q}- {Q}^*\|\le\gamma_1\|A({\bf c}^*)-P\Sigma^\ast Q^T\|.
\end{equation*}

{\rm(iii)}  There exist    $r_2,\;\gamma_2\in(0,+\infty)$ such that, for any $(P, Q)\in\mathcal{O}(m)\times\mathcal{O}(n)$ satisfying
${\rm d}_{\Xi(\mathbf{c}^*)}(P,Q)\le r_2  $    and  $\|J_{P,Q}^{-1}\|\le\alpha$,
the following two inequalities hold for each  ${\bf c} \in \mathbb{R}^{ n}$:
\begin{equation*}\label{q256}
{\rm d}_{\Xi(\mathbf{c}^*)}(P,Q) \le \gamma_2\|A({\bf c})-P\Sigma^*Q^T\|
\;\mbox{ and }\;
\| {\bf c}-\mathbf{c}^*\| \le \gamma_2\|A({\bf c})-P\Sigma^*Q^T\|.
\end{equation*}
\end{lemma}

\subsection{Proofs of convergence  results}


%
%
In the remainder, we   always assume that    $\{\Omega_k:=(\mathbf{c}_k,P_k,Q_k)\}$   is a sequence generated by Algorithm 2.
Clearly, $\{\Omega_k\}\subseteq {\cal W} $.  We begin with the following useful lemma.

\begin{lemma}\label{remark-2024}  
	The sequence $\{\Phi_{\Omega_{k}}(0,0,0)\}$ is monotonically decreasing.
\end{lemma}
\begin{proof} 
	Fix  $k\in\IN$ and let $ ({\bf d}_k, X_k, Y_k)$ be  generated by Algorithm 1.  In the case when   \eqref{condition} holds,   $\|X_k\|\le1$ and $\|Y_k\|\le1$. Hence,    one obtains from  the definition of $\Phi_\Omega$ in \eqref{merit-1}, and \eqref{ineq-2025-03} (with $\mathbf{c}_{k}+{\bf d}_k, X_k, Y_k$ in place of  $\mathbf{c}, X, Y$) that    \begin{equation}\Phi_{\Omega_{k+1}}(0,0,0)\le\Phi_{\Omega_k}({\bf d}_k,X_k,Y_k).  \label{260724}\end{equation}
This, together with \eqref{condition}, gives $\Phi_{\Omega_{k+1}}(0,0,0)\le\Phi_{\Omega_{k}}(0,0,0).$
If   \eqref{condition} fails to hold,
Step 5 in Algorithm 2 is executed. Then, similarly, we verify  that   \eqref{260724} holds with  $\alpha_k\mathbf{d}_k, \alpha_kX_k, \alpha_kY_k$ in place of $ \mathbf{d}_{k},X_k,Y_k$, which,  together   
with \eqref{armijo}, implies  $\Phi_{\Omega_{k+1}}(0,0,0)\le\Phi_{\Omega_{k}}(0,0,0)$  because
$ \langle  \nabla\Phi_{\Omega_k}(0,0,0),(\mathbf{d}_k,X_k,Y_k)\rangle\le0$ by Step 4 in Algorithm 2. Hence, the conclusion follows, completing the proof.
\end{proof}

Now we are ready to prove Theorem \ref{prop1-2024}.

\noindent{\it Proof of Theorem \ref{prop1-2024}.}  
Let  $ \Omega^*: =(\mathbf{c}^*,P^*,Q^*)$ be an accumulation point of $ \{ \Omega_{k}\}$ and
let   $\{ \Omega_{k_i}\}$   be a subsequence of   $\{ \Omega_k\}$
such that $\lim\limits_{i\to\infty} \Omega_{k_i}= \Omega^*$. Without loss of generality, we assume that  ${\Phi_{\Omega^*}(0,0,0)}\neq0.$
Set
$ N_1:= \{i:   \mbox{  \eqref{condition} holds   for } k=k_i \}.$ Following similar arguments as in the proof of \cite[Proposition 4.1]{Bao-2019}, one checks that
$N_1$ is finite. 
Consequently,
without loss of generality, we assume that  Step 5 is executed for each $k_i$.   Assume on the contrary that
$  \Omega^* $  is not a stationary point of \eqref{ISVP-1} .  
Then,      thanks  to  ${\Phi_{\Omega^*}(0,0,0)}\neq0$, one has
\begin{equation}\lim_{i\to\infty} \nabla\Phi_{\Omega_{k_i}}(0,0,0)= \nabla\Phi_{\Omega^*}(0,0,0)\neq(0,0,0).\label{derivative-31}\end{equation}
Below, we show that    $\{(\mathbf{d}_{k_i},X_{k_i},Y_{k_i})\}_{i\in\IN}$ is bounded.
Granting this, following  similar arguments as in the proof of \cite[Propositions 1.2.1]{Ber-1995}, one   can verify  that there is a contract and so $  \Omega^* $  is  a stationary point of \eqref{ISVP-1}. 
To proceed,
write \[ N_2:= \{i| \langle \nabla\Phi_{\Omega_{k_i}}(0,0,0),(\mathbf{d}_{{k_i}},X_{k_i},Y_{k_i})\rangle\le -\rho \|\nabla\Phi_{\Omega_{k_i}}(0,0,0)\|^2 \}.\] In the case when $N_2$ is finite, by Algorithm 2, there exists a positive integer $K$ such that  $(\mathbf{d}_{k_i},X_{k_i},Y_{k_i})=- \nabla\Phi_{\Omega_{k_i}}(0,0,0)$ for each $i\ge K$ and so  $\{(\mathbf{d}_{k_i},X_{k_i},Y_{k_i})\}_{i\in\IN}$ is bounded  by \eqref{derivative-31}. In the case when $ N_2$ is infinite, in view of  \eqref{derivative-31}, we only need to  prove that $\{(\mathbf{d}_{k_i},X_{k_i},Y_{k_i})\}_{i\in N_2}$ is bounded. Fix ${i\in N_2}$. By Step 2 in Algorithm 2, $ \mathbf{d}_{k_i}$ is the solution of the following equation:
$$
(J_{P_{k_i},Q_{k_i}}^TJ_{P_{{k_i}},Q_{k_i}}+\lambda_{k_i} \mathbb{I}) \mathbf{d}_{k_i}={\bf r}_{k_i}-J_{P_{k_i},Q_{k_i}}^T(J_{P_{k_i},Q_{k_i}} \mathbf{c}_{k_i}  -\boldsymbol{\sigma}^*+\mathbf{b}_{k_i}). $$ Recall from Step 2 in  Algorithm 1 and \eqref{merit-1} that  $\lambda_{k_i} =   \mu_1 \|A(\mathbf{c}_{k_i})-P_{k_i}\Sigma^*Q_{k_i}^T\|^\beta =\mu_1\Phi_{\Omega_{k_i}}(0,0,0)^\beta,$   and   that  $\{\Phi_{\Omega_{k}}(0,0,0)\}$ is monotonically decreasing (see  Lemma \ref{remark-2024}). Since $\lim\limits_{i\to\infty}\Phi_{\Omega_{k_i}}(0,0,0)={\Phi_{\Omega^*}(0,0,0)}>0$, there exists $\lambda>0$ satisfying  $\lambda_{k_i}\ge\lambda$ for all $i\in\IN$. Hence, $J_{P_{k_i},Q_{k_i}}^TJ_{P_{{k_i}},Q_{k_i}}+\lambda_{k_i} \mathbb{I}$ is positive definite and  $\|(J_{P_{k_i},Q_{k_i}}^TJ_{P_{{k_i}},Q_{k_i}}+\lambda_{k_i} \mathbb{I})^{-1}\|\le\frac{\sqrt{n}}\lambda$. Thus,
\begin{equation} \|\mathbf{d}_{k_i}\|\le \frac{\sqrt{n}}\lambda\left(\|{\bf r}_{k_i}\|+\|J_{P_{k_i},Q_{k_i}}^T(J_{P_{k_i},Q_{k_i}} \mathbf{c}_{k_i}  -\boldsymbol{\sigma}^*+\mathbf{b}_{k_i})\|\right).\label{eq-2024-10-14}\end{equation}
Note   by  \eqref{eq-2024-09-12} and \eqref{merit-1} that  
\begin{equation}\|\mathbf{r}_{{k_i}}\|  \le\mu_2\|A(\mathbf{c}_{k_i})-P_{k_i}\Sigma^*Q_{k_i}^T\|^\beta =\mu_2\Phi_{\Omega_{k_i}}(0,0,0)^\beta.  \label{rk-2024}\end{equation} 
Note further that $\|J_{P_{k_i},Q_{k_i}}\|\le n^2\max\limits_j\|A_j\|$ and $J_{P_{k_i},Q_{k_i}} \mathbf{c}_{k_i}  -\boldsymbol{\sigma}^*+\mathbf{b}_{k_i}$ is composed of the diagonal entries of $P_{k_i}^TA(\mathbf{c}_{k_i})Q_{k_i}-\Sigma^*$ which means  that
$$\|J_{P_{k_i},Q_{k_i}} \mathbf{c}_{k_i}  -\boldsymbol{\sigma}^*+\mathbf{b}_{k_i}\|\le \|P_{k_i}^TA(\mathbf{c}_{k_i})Q_{k_i}-\Sigma^*\|=\Phi_{\Omega_{k_i}}(0,0,0).$$
Consequently,
it follows from \eqref{eq-2024-10-14} and \eqref{rk-2024} that $$\|\mathbf{d}_{k_i}\|\le \frac{\sqrt{n}}\lambda\left(\mu_2\Phi_{\Omega_{k_i}}(0,0,0)^\beta+
n^2\max_j\|A_j\| \Phi_{\Omega_{k_i}}(0,0,0)\right).$$
Thanks to $\lim\limits_{i\to\infty} \Phi_{\Omega_{k_i}}(0,0,0)=\Phi_{\Omega^*}(0,0,0)$, we conclude   that $\{\mathbf{d}_{k_i}\}_{i\in N_2}$ is bounded. Furthermore, 
since $\{{\bf c}_{k_i}\}$ is bounded, it follows that  $\{{\bf c}_{k_i}+\mathbf{d}_{k_i}\}_{i\in{N}_2}$ is bounded.
Then, by the fact   that $$ \|W_{k_i}\| = \|P_{k_i}^TA({\bf c}_{k_i}+\mathbf{d}_{k_i})Q_{k_i}\| = \|A({\bf c}_{k_i}+\mathbf{d}_{k_i})\|,$$ we have that $\{\|W_{k_i}\|\}_{i\in{N}_2}$ is bounded. Therefore, in view of  Step 2 in Algorithm 2, one checks that the sequences
$\{\|X_{k_i}\|\}_{i\in{N}_2}$ and $\{\|Y_{k_i\|}\}_{i\in{N}_2}$ are bounded. Consequently, $\{(\mathbf{d}_{k_i},X_{k_i},Y_{k_i})\}_{i\in{N}_2}$ is bounded and 
the proof is complete.
$\qed$

\bigskip
%

Recall that $S^*$ is the solution set  of   ISVP \eqref{S}.
To furnish the proof of Theorem \ref{theorem-2024}, we first establish two crucial lemmas. To do this, fix  $\alpha\in(0,+\infty)$ and $\mathbf{c}^*\in S^* $. Furthermore, we
write, for simplicity, $W^*:=\{{\bf c}^{\ast}\}\times\Xi({\bf c}^{\ast})$, and define the distance to  $W^*$ by \begin{equation*}
{\rm d}_{W^*}({\bf c},P,Q):=\|{\bf c}-{\bf c}^{\ast}\|+ {\rm d}_{\Xi({\bf c}^{\ast})}(P,Q) \quad{\rm for\; each}\quad ({\bf c},P,Q)\in{\cal W}.
\end{equation*}

\begin{lemma}\label{estdklinear7} There exist    $r\in(0, 1]$     and $\gamma\in[1,+\infty)$ such that,
for any $k\in \IN^*$,  if    $({\bf c}_k, P_k, Q_k)$ satisfies 
\begin{equation}\label{q1.7bef} {\rm d}_{W^*}({\bf c}_k, P_k, Q_k)\le r \quad  \mbox{  and  }\quad\|J_{P_k,Q_k}^{-1}\|\le\alpha, \;
\end{equation}
then the following inequalities  hold for
$   ({\bf d}_k,    X_{k}, Y_{k})$ generated  by Algorithm 1:
\begin{gather}\|X_{k}\|+\|Y_{k}\|\le\gamma\|A({\bf c}_{k})-P_k\Sigma^*Q_k^T\|,\label{mu-2025-3} \\
\|{\bf d}_{k}\|+\|P_{k}\Gamma(X_k)-P_k\|+\|Q_{k}\Gamma(Y_k)-Q_k\|\le  \gamma{\rm d}_{W^*}({\bf c}_k, P_k, Q_k), \label{mainlemma4}\\   \| A(\mathbf{c}_{k}+{\bf d}_k)-P_{k}\Gamma(X_k)\Sigma^*(Q_{k}\Gamma(Y_k))^T\| \le  \gamma \|A({\bf c}_{k})-P_k\Sigma^*Q_k^T\|^\beta,\label{eq-1.2a}   \end{gather}
and, if additionally     ${\rm d}_{\Xi({\bf c}^{\ast})}(P_{k}\Gamma(X_k),Q_{k}\Gamma(Y_k))\le r$,
\begin{gather}
\|{\bf c}_{k}+{\bf d}_k-{\bf c}^{\ast}\|\le \gamma{\rm d}_{W^*}^\beta({\bf c}_{k},P_k,Q_k),\label{mainlemmafadd}\\
{\rm d}_{\Xi({\bf c}^{\ast})}(P_{k}\Gamma(X_k),Q_{k}\Gamma(Y_k))\le \gamma{\rm d}_{W^*}^\beta({\bf c}_{k},P_k,Q_k).\label{mainlemmafpq}
\end{gather}
\end{lemma}

\begin{proof} 
By Lemma  \ref{addle} (iii), there exist  $r_2$, $\gamma_2>0$ such that  for any  $(P, Q)\in \mathcal{O}(m)\times\mathcal{O}(n)$
satisfying  $\|J_{P,Q}^{-1}\|\le 2\alpha$, the following   implications   hold  for each   ${\bf c} \in \mathbb{R}^{ n}$:
\begin{gather}{\rm d}_{\Xi({\bf c}^{\ast})}(P,Q) \le r_2
\Longrightarrow
\| {\bf c}-\mathbf{c}^*\| \le \gamma_2\|A({\bf c})-P\Sigma^*Q^T\|;\label{implication-w1}\\
{\rm d}_{\Xi({\bf c}^{\ast})}(P,Q) \le r_2
\Longrightarrow{\rm d}_{\Xi({\bf c}^{\ast})}(P,Q)\le \gamma_2\|A({\bf c})-P\Sigma^*Q^T\|.
\label{implication-w1a}\end{gather}
According to  \cite[Lemma 2.3]{Wang}, let $\omega>0$ be the constant such that
for any  $(Z,X,Y)\in\mathbb{R}^{m\times n}\times\mathcal{S}(m)\times\mathcal{S}(n)$  satisfying
$X\Sigma^*-\Sigma^* Y=Z,$
\begin{equation*}
[X]_{ij}=0 \quad \mbox{for all}\;\; 1\le i,\; j\le s  \;\;
\mbox{or}\;\; n-t+1\le i,\;j\le m,
\end{equation*}
and
$
[Y]_{ij}=0 \; \mbox{for all}\;\;  n-t+1\le i,\;j\le n,
$
the following inequality holds:
\begin{equation}\label{xynorm}
\|X\|+\|Y\| \le \omega\|Z\|.
\end{equation}
As in \eqref{lipschitz}, let $L=\sqrt{\Sigma_{i=1}^n\|A_i\|^2}.$  Write
$
L_1:=\max\{L,\|\Sigma^*\|_2\}$,
\begin{equation}\label{ertde-2024-10}\zeta_1:=\sqrt{n}\alpha^2(\mu_2+n^{2}\max\limits_i\|A_i\|),\; \zeta_2:= \alpha(\mu_2+\mu_1\zeta_1), \; \mu:=\sqrt{2}\omega \left(1+ L\zeta_1+\zeta_2\right)\end{equation} and $$\theta:=\left((6+8n\alpha^2 L^2)\left(\frac{ e}{(3-e)^2}\|\Sigma^*\|_2\right)^2+(8nL^2+1)\zeta_2^2L_1^{2\beta} \right)^{\frac12}.$$
Set
\begin{gather}
\bar\gamma:=\max\left\{1,\;(\zeta_1+2\mu)L_1,\;16n^2\alpha^2\mu^2 L_1^2\max\limits_j\|A_j\|^2,\;\gamma_2(\theta+   (e+1)\mu^2 L_1^2\|\Sigma^*\|_2)\right\},\label{ertde-86}\\
\gamma:=\max\left\{\mu, \; \bar\gamma,\; 2^\beta\bar\gamma\gamma_2^{\beta-1} \right\},
\end{gather} and
\begin{equation} \label{def-of-r}
r: =\min\left\{\frac14,\;\frac1{2L_1},\;r_2,\; \frac{1}{2\mu L_1},\;\frac1{4n\alpha\gamma\max\limits_j\|A_j\|}\right\}.
\end{equation}
Clearly,  $r\in(0, 1]$     and $\gamma\in[1,+\infty)$.
Below, we show that $r$  and $\gamma$ are   as desired. To do this, fix $k\in \IN$, and let    $({\bf c}_k, P_k, Q_k)$ be given in Algorithm 1 to satisfy \eqref{q1.7bef}. Choose  $(P^{*},Q^{*})\in \Xi({\bf c}^{\ast})$, i.e.,
$A(\mathbf{c}^{*})= P^{*}\Sigma^*(Q^{*})^T$. Then, 
by \eqref{lipschitz} and the definition of $L_1$, we deduce
\begin{equation*}\begin{array}{ll}\|A({\bf c}_{k})-P_k\Sigma^*Q_k^T\|&\le\|A({\bf c}_{k}) -A(\mathbf{c}^{*})\|+ \| A(\mathbf{c}^{*})-P_k\Sigma^*Q_k^T\|\\
&\le L_1 (\|\mathbf{c}_k-\mathbf{c}^{*}\|+\|P_k-P^{*}\|+\|Q_k-Q^{*} \|).
\end{array}\label{q22-2024}\end{equation*}
Since $(P^{*},Q^{*})\in \Xi({\bf c}^{\ast})$ is arbitrary, it follows that
\begin{equation}\|A({\bf c}_{k})-P_k\Sigma^*Q_k^T\|\le L_1(\|{\bf c}_{k}-{\bf c}^{\ast}\|+{\rm d}_{\Xi({\bf c}^{\ast})}(P_k,Q_k))=L_1{\rm d}_{W^*}({\bf c}_{k},P_k,Q_k)\le  L_1r\le 1,
\label{q22}\end{equation} where the last inequality holds because of the definition of $r$ in \eqref{def-of-r}.
Now,   let
$   ({\bf d}_k,    X_{k}, Y_{k})$  be   generated by Algorithm 1. Then, by \eqref{eq-2024-09-06} and the definition of   residual ${\bf r}_k$, one has   \begin{equation}(J_{P_{k},Q_k}^TJ_{P_{k},Q_k} +\lambda_k \mathbb{I})\mathbf{d}_k={\bf r}_k-J_{P_{k},Q_k}^T(J_{P_{k},Q_k}\mathbf{c}_k-\boldsymbol{\sigma}^*+\mathbf{b}_{k}). \label{eq-2024-09-08}\end{equation}
Since  $  J_{P_k,Q_k}  $ is nonsingular   and $\lambda_k\ge0$, one verifies that $J_{P_{k},Q_k}^TJ_{P_{k},Q_k} +\lambda_k \mathbb{I}$ is positive definite and so $\mathbf{d}_k$ is well-defined.
Set \begin{equation}  \overline{\mathbf{r}}_k:=(J_{P_{k},Q_k}^T)^{-1}({\bf r}_k - \lambda_k\mathbf{d}_k)\;\; \mbox{and}\;\; R_k:={\rm diag}(\overline{\mathbf{r}}_k).\label{eq-2024-09-09}\end{equation}   Then, \eqref{eq-2024-09-08} is reduced to
$ J_{P_{k},Q_k}(\mathbf{c}_{k}+{\bf d}_k) -\boldsymbol{\sigma}^*+\mathbf{b}_{k}=\overline{\mathbf{r}}_k, $
and one checks (see also \cite[Page 8]{Wang}) by Step 4 in Algorithm 1 that
\begin{equation*}\label{dengshi-2024-9}
[Z_k]_{ij}:=[X_{k}\Sigma^*- \Sigma^*  Y_{k}]_{ij}=\left\{\begin{array}{ll}
-[P^T_kA(\mathbf{\mathbf{c}}_{k}+\mathbf{\mathbf{d}}_{k})Q_k]_{ji},\quad     &\mbox{for each } (i,j)\in \cal I,\\
0, &\mbox{for each }(i,j)\in \cal J,\\
\;[P^T_kA(\mathbf{\mathbf{c}}_{k}+\mathbf{\mathbf{d}}_{k})Q_k- \Sigma^*-R_k]_{ij},&\mbox{otherwise},
\end{array}
\right.
\end{equation*}
where ${\cal I}$ and ${\cal J}$ are respectively defined by
\begin{equation*}\label{I_J}
{\cal I}:=\{(i,j):1\le i<j\le s\}\quad\mbox{and}\quad{\cal J}:=\{(i,j):n-t+1\le i\le m,n-t+1\le j\le n\}.
\end{equation*}
%
Consequently,   we have  $
X_{k}\Sigma^*-\Sigma^*Y_{k}=Z_k
$ and
\begin{equation}\label{q14}\begin{array}{ll}\|Z_k\|^2&\le2\|P_{k}^TA(\mathbf{\mathbf{c}}_{k}+\mathbf{\mathbf{d}}_{k})Q_{k}-\Sigma^*-R_k\|^2\\
&\le2(\|P_{k}^TA(\mathbf{c}_k)Q_{k}-\Sigma^*\|+\|P_{k}^T(A(\mathbf{\mathbf{c}}_{k}+\mathbf{\mathbf{d}}_{k})-A({\bf c}_{k}))Q_k\|+\|R_k\|)^2\\
&\le2  (\|A({\bf c}_{k})-P_k\Sigma^*Q_k^T\|+L\| {\bf d}_{k}\|+\|R_k\|)^2,\end{array}\end{equation} where the last inequality holds due to \eqref{lipschitz}.
Hence, applying \cite[Lemma 2.3]{Wang}, one sees that \eqref{xynorm} holds with $X_k.\;Y_{k},\;Z_k$ in place of  $X,\;Y,\;Z$. 
Therefore, using   \eqref{q14}, we have
\begin{equation}\label{q11} \|X_{k}\|+\|Y_{k}\|  \le  \omega \|Z_k\|\le\sqrt{2}\omega(\|A({\bf c}_{k})-P_k\Sigma^*Q_k^T\|+L\|{\bf d}_{k}\|+\|R_k\|).\end{equation}
By \eqref{eq-2024-09-08}, one has  \begin{equation}\|\mathbf{d}_k\|\le\|(J_{P_{k},Q_k}^TJ_{P_{k},Q_k} +\lambda_k \mathbb{I})^{-1}\|(\|{\bf r}_k\|+\|J_{P_{k},Q_k}^T\|\cdot\| J_{P_{k},Q_k}\mathbf{c}_k-\boldsymbol{\sigma}^*+\mathbf{b}_{k}\|). \label{eq-2024-09-08-10}\end{equation}
Since $\| J_{P_k,Q_k}^{-1}\|_2\le\| J_{P_k,Q_k}^{-1}\|\le\alpha$   and $\lambda_k\ge0$, one checks by elementary calculation  that  $\| (J_{P_{k},Q_k}^TJ_{P_{k},Q_k} +\lambda_k \mathbb{I})^{-1}\|_2\le\alpha^2 $ and so   $\| (J_{P_{k},Q_k}^TJ_{P_{k},Q_k} +\lambda_k \mathbb{I})^{-1}\| \le\sqrt{n}\alpha^2 $. 
Moreover, note   that \begin{equation}\|  J_{P_{k},Q_k}^T\|\le n^2\max\limits_i\|A_i\|,\label{eq-2024-09-08-11}\end{equation} and that
$$\|J_{P_{k},Q_k}\mathbf{c}_k-\boldsymbol{\sigma}^*+\mathbf{b}_{k}\|\le\|P_k^TA({\bf c}_{k})Q_k-\Sigma^*\|$$(as $J_{P_{k},Q_k}\mathbf{c}_k-\boldsymbol{\sigma}^*+\mathbf{b}_{k}$ is composed of the diagonal entries of $P_k^TA({\bf c}_{k})Q_k-\Sigma^*$).
Thus, thanks to \eqref{eq-2024-09-12}, it follows from \eqref{eq-2024-09-08-10} that
\begin{equation}\|\mathbf{d}_k\|\le\zeta_1 \|A({\bf c}_{k})-P_k\Sigma^*Q_k^T\| \label{eq-2024-09-08-12}\end{equation}
where  $\zeta_1$ is given by \eqref{ertde-2024-10} (noting that $\|A({\bf c}_{k})-P_k\Sigma^*Q_k^T\|\le 1$ by \eqref{q22}).
Combining this with  \eqref{eq-2024-09-09},   \eqref{eq-2024-09-12} and  $  \lambda_k= \mu_1 \|A(\mathbf{c}_k)-P_k\Sigma^*Q_k^T\|^\beta$  yields  
\begin{equation*}\|R_k\|=\| \overline{\mathbf{r}}_k\|\le\|(J_{P_{k},Q_k}^T)^{-1}\|(\|{\bf r}_k\|+ \lambda_k\|\mathbf{d}_k\|)\|\le \zeta_2\|A({\bf c}_{k})-P_k\Sigma^*Q_k^T\|^\beta,\label{eq-2024-09-11}\end{equation*}  where $\zeta_2$ is given by \eqref{ertde-2024-10}. 
Substituting  this and \eqref{eq-2024-09-08-12} into \eqref{q11}, and using the definition of $\mu$ and $\gamma$, we get
\begin{equation*}\|X_{k}\|+\|Y_{k}\|\le\mu\|A({\bf c}_{k})-P_k\Sigma^*Q_k^T\|\le\gamma\|A({\bf c}_{k})-P_k\Sigma^*Q_k^T\| \end{equation*} (noting again that $\|A({\bf c}_{k})-P_k\Sigma^*Q_k^T\|\le 1$) and so \eqref{mu-2025-3} is checked.
This together with \eqref{q22} gives 
\begin{equation*}\label{hk}\|X_{k}\|+\|Y_{k}\|\le \mu L_1{\rm d}_{W^*}({\bf c}_{k},P_k,Q_k)\le  \mu L_1r\le1\end{equation*}
(due to $r\le \frac{1}{2\mu L_1}$).
Then, applying  the second inequality in  \eqref{ineq-2-wa1} with $X_k$ (or $Y_k$) in place of $X$, we have   
\begin{equation*}\label{pk1}\|P_{k}\Gamma(X_k)-P_k\|+\|Q_{k}\Gamma(Y_k)-Q_k\|\le 2(\|X_k\|+\|Y_k\|)\le2\mu L_1{\rm d}_{W^*}({\bf c}_{k},P_k,Q_k),\end{equation*}
which, together with \eqref{eq-2024-09-08-12} and \eqref{q22}, implies 
\eqref{mainlemma4}  as $\gamma\ge\bar\gamma\ge(\zeta_1 +2\mu)L_1$.

Below, we prove \eqref{eq-1.2a}. To   do this, using \eqref{q1.7bef} and the fact $r\le r_2$, it follows from implications    \eqref{implication-w1}  and \eqref{implication-w1a}   (with $(P_{k},Q_{k})$ in place of  $(P,Q)$) that  ${\rm d}_{W^*}({\bf c}_{k},P_k,Q_k)\le2\gamma_2 \|A({\bf c}_{k})-P_{k}\Sigma^* Q_{k}^T\|$. Therefore, it is sufficient to verify that
\begin{equation}\label{lambda}
\|A({\bf c}_{k}+{\bf d}_k)-P_{k}\Gamma(X_k)\Sigma^* (Q_{k}\Gamma(Y_k))^T\|\le \frac{\bar\gamma}{\gamma_2}{\rm d}_{W^*}^\beta({\bf c}_{k},P_k,Q_k) \end{equation}
(noting that    $\gamma\ge2^\beta{\bar\gamma}\gamma_2^{\beta-1}$). To this end,
note that
\begin{equation*}\begin{array}{ll}& \|A({\bf c}_{k}+{\bf d}_k)-P_{k}\Gamma(X_k)\Sigma^* (Q_{k}\Gamma(Y_k))^T\| \\
& \le \|A({\bf c}_{k}+{\bf d}_k)-P_ke^{X_{k}}\Sigma^*(Q_ke^{Y_{k}})^T\|+  \| P_ke^{X_{k}}\Sigma^*(Q_ke^{Y_{k}})^T-P_{k}\Gamma(X_k)\Sigma^* (Q_{k}\Gamma(Y_k))^T\|. \end{array}\end{equation*}
Following the lines of arguments as done    for    \cite[(3.51) and (3.52)]{Wang}, one can check  that
\begin{equation*}\label{below-2}
\|A({\bf c}_{k}+{\bf d}_k)-P_ke^{X_{k}}\Sigma^*(Q_ke^{Y_{k}})^T\|
\le (\theta+  e\mu^2 L_1^2\|\Sigma^*\|_2){\rm d}_{W^*}^\beta({\bf c}_{k},P_k,Q_k)
\end{equation*} and
\begin{equation*}\label{below-1}
\|\| P_ke^{X_{k}}\Sigma^*(Q_ke^{Y_{k}})^T-P_{k}\Gamma(X_k)\Sigma^* (Q_{k}\Gamma(Y_k))^T\|\|\le \mu^2 L_1^2\|\Sigma^*\|_2{\rm d}_{W^*}^2({\bf c}_{k},P_k,Q_k).
\end{equation*}
Hence, \eqref{lambda}  holds because  $\theta+  (e+1)\mu^2 L_1^2\|\Sigma^*\|_2\le\frac{\bar\gamma}{\gamma_2}$  by \eqref{ertde-86},   and ${\rm d}_{W^*}({\bf c}_{k},P_k,Q_k) \le  r\le1 $  due to assumption \eqref{q1.7bef} and \eqref{def-of-r}.

To prove \eqref{mainlemmafadd} and \eqref{mainlemmafpq},
we assume that
${\rm d}_{\Xi({\bf c}^{\ast})}(P_{k}\Gamma(X_k),Q_{k}\Gamma(Y_k))
\le r$.
Recall   by   assumption that $\|J_{P_k,Q_k}^{-1}\|\le\alpha$.
Then, we deduce  from \eqref{q1.7bef}, \eqref{mainlemma4} and the definition of $r$ in \eqref{def-of-r} that
$$\|P_{k}\Gamma(X_k)-P_k\|+\|Q_{k}\Gamma(Y_k)-Q_k\|\le 2r\gamma\le\frac1{2n\alpha\max\limits_j\|A_j\|}<\frac1{2n\| J_{P_k,Q_k}^{-1}\|\max\limits_j\|A_j\|}.$$
This implies Lemma \ref{addle} (i) is applicable (with $(P_{k}\Gamma(X_k),Q_{k}\Gamma(Y_k)), (P_{k},Q_{k})$ in place of $(P,Q), (\bar P, \bar Q)$) and so  $\|J_{P_{k}\Gamma(X_k),Q_{k}\Gamma(Y_k)}^{-1}\|\le2\alpha$.
Thus, applying implications    \eqref{implication-w1}  and \eqref{implication-w1a}   (with ${\bf c}_k+{\bf d}_k,  P_{k}\Gamma(X_k),Q_{k}\Gamma(Y_k) $ in place of  ${\bf c}, P,Q $), we obtain
\begin{equation*}
\|{\bf c}_{k}+{\bf d}_k- {\bf c}^{\ast}\|\le \gamma_2\|A({\bf c}_{k}+{\bf d}_k)-P_{k}\Gamma(X_k)\Sigma^* (Q_{k}\Gamma(Y_k))^T\| \label{a-2025}\end{equation*} and
\begin{equation*}
{\rm d}_{\Xi({\bf c}^{\ast})}(P_{k}\Gamma(X_k),Q_{k}\Gamma(Y_k))\le \gamma_2\|A({\bf c}_{k}+{\bf d}_k)-P_{k}\Gamma(X_k)\Sigma^* (Q_{k}\Gamma(Y_k))^T\|,\label{b-2025}
\end{equation*} respectively.
Hence, \eqref{mainlemmafadd} and \eqref{mainlemmafpq}  follow  directly from  \eqref{lambda} (noting $\bar \gamma\le\gamma$).
The proof is complete. \end{proof}

\begin{lemma}\label{local3.2}    Let  $r$ and $\gamma$ be the constants determined in Lemma \ref{estdklinear7} such that    the properties  stated there are satisfied.
Then, there exists       $\delta\in(0,\frac{r}2]$   such that, for any $K,N\in\IN^*$, if  
\eqref{condition} holds for all $N\le k\le N+K$ 
and  $(\mathbf{c}_N,P_N,Q_N)$
satisfies 
\begin{equation}\label{uovoini11} \|\mathbf{c}_N-\mathbf{c}^{\ast}\|< \delta,\; \|A({\bf c}_N)-P_N\Sigma^*Q_N^T\|\le\delta\; \mbox{  and }  \|J_{P_N,Q_N}^{-1}\|\le\frac\alpha2,\;\;
\end{equation} 
then the following assertions hold   for each $N\le k\le N+K$: \begin{gather}
J_{P_{k+1},Q_{k+1}}\; \mbox{ is nonsingular  and }\; \|J_{P_{k+1},Q_{k+1}}^{-1}\|\le \alpha, \label{thepk1-2026-1}\\
\|{\bf c}_{k+1}-{\bf c}_{k}\|+\|P_{k+1}-P_k\|+\|Q_{k+1}-Q_k\|\le   \gamma{\rm d}_{W^*}({\bf c}_{k},P_k,Q_k), \label{mainlemma4-thm3.1}\\
{\rm d}_{W^*}({\bf c}_{k+1},P_{k+1},Q_{k+1})\le 2\gamma {\rm d}_{W^*}^\beta({\bf c}_{k},P_k,Q_k),
\label{mainlemmafadd-wa2}\\
{\rm d}_{W^*}({\bf c}_{k+1},P_{k+1},Q_{k+1})\le \delta\Big(\frac12\Big)^{\beta^{k-N+1}}.\label{thepka}
\end{gather}
\end{lemma}

\begin{proof} Let  $ r_1$ and $\gamma_1$ be the constants determined in Lemma \ref{addle} (ii)  such that    the properties  stated there are satisfied. 
For simplicity, we assume that $\gamma_1\ge1$.
As previously defined, let
$L:=\sqrt{\Sigma_{i=1}^n\|A_i\|^2}.$
Write
$ q:=1+(1+L){\gamma_1} $ and $p:=\frac1{1-\left(\frac12\right)^{\beta(\beta-1)}}$.
Let   \begin{equation}\label{etaeps}
\delta: =\min  \left\{\frac{r_1}{1+2L}, \;\frac{r}{2q\gamma+2(1+L){\gamma_1}},\; \left(\frac1{{8\gamma q^\beta}}\right)^{\frac1{\beta -1}}, \frac{1}{2n\alpha q p \gamma\max\limits_j\|A_{j}\|} \right\}.
\end{equation}
Then, $0<\delta\le \frac{r}2$.
Below, we show that $\delta$  is  as desired.
To do this, let
$K,N\in\IN^*$ such that
\eqref{condition} holds for all $N\le k\le N+K$, and  $(\mathbf{c}_N,P_N,Q_N)$
satisfies  \eqref{uovoini11}.      Then,
\begin{equation}\label{eq-2024-09-4}
\|{\bf c}_{N}-{\bf c}^{\ast}\|<\delta\le \frac{r}2\quad\mbox{and}\quad \|J_{P_N,Q_N}^{-1}\|   \le\frac\alpha2.
\end{equation}
On the other hand, by \eqref{uovoini11}, \eqref{lipschitz} and the definition of $\delta$, we have
\begin{equation*}\|A(\mathbf{c}^{\ast})-P_N\Sigma^*Q_N^T\|\le\|A(\mathbf{c}_N)-P_N\Sigma^*Q_N^T\|+\|A(\mathbf{c}_N)-A(\mathbf{c}^{\ast})\|\le(1+L)\delta\le  r_1.\label{eq-2024-09-3}\end{equation*}
Thus, thanks to Lemma \ref{addle}   (ii), there exists $({P}^*,{Q}^*)\in\Xi({\bf c}^{\ast})$ such that
\begin{equation*}
\|{P}_N- {P}^*\|+\|{Q}_N- {Q}^*\|\le{\gamma_1}\|A({\bf c^*})-P_N\Sigma^*Q_N^T\|\le(1+L){\gamma_1}\delta,
\end{equation*}
and so
\begin{equation}\label{q1.7hou}
{\rm d}_{\Xi({\bf c}^{\ast})}(P_{N},Q_{N}) \le(1+L){\gamma_1}\delta\le \frac{r}2.\end{equation}
Combining this with \eqref{eq-2024-09-4} yields  \begin{equation}\label{q1.7hou-wa3} {\rm d}_{W^*}({\bf c}_N,P_N,Q_N)=\|{\bf c}_N-{\bf c}^{\ast}\|+
{\rm d}_{\Xi({\bf c}^{\ast})}(P_{N},Q_{N}) \le(1+(1+L){\gamma_1})\delta=q\delta.\end{equation}  
%
%

Below, we show by mathematical induction   that, for each $N\le k\le N+K$, \eqref{thepk1-2026-1}-\eqref{thepka} hold,  and
\begin{equation}\label{thepk1}
\|P_{k+1}-P_{k}\|+\|Q_{k+1}-Q_k\|\le  q\gamma \delta\Big(\frac12\Big)^{\beta^{k-N}}. \end{equation}
To do this, note by \eqref{eq-2024-09-4} and \eqref{q1.7hou}   that \eqref{q1.7bef} holds for $k=N$.
Hence,    Lemma \ref{estdklinear7}   is applicable for $k=N$ and so   \eqref{mainlemma4-thm3.1}   holds  for $k=N$. This together with \eqref{q1.7hou-wa3} gives   \begin{equation}\label{260729-1}\|P_{N+1}-P_N\|+\|Q_{N+1}-Q_N\|\le  \gamma {\rm d}_{W^*}({\bf c}_N,P_{N},Q_{N}) \le  q\gamma\delta\le  qp\gamma\delta \end{equation} (noting that $p>1$).
Therefore, \eqref{thepk1} holds for $k=N$.
Moreover, using   \eqref{etaeps}  and \eqref{eq-2024-09-4}, we have
$$ \|P_{N+1}-P_N\|+\|Q_{N+1}-Q_N\|
\le\frac{1}{2n\alpha\max\limits_j\|A_{j}\|}\le\frac{1}{2n\|J_{P_N,Q_N}^{-1}\|\max\limits_j\|A_{j}\|}.$$
Thus, Lemma \ref{addle} (i) (with $(P_{N+1},Q_{N+1})$, $(P_N,Q_N)$ in place of  $(P,  Q)$, $(\bar{P},\bar{Q})$) is applicable to concluding that
$J_{P_{N+1},Q_{N+1}}$ is nonsingular and
\[
\begin{aligned}
	\|J_{P_{N+1},Q_{N+1}}^{-1}\|
	&\le \frac{\|J_{P_N,Q_N}^{-1}\|}
	{1-n\|J_{P_N,Q_N}^{-1}\|\max_j\|A_j\|
		\bigl(\|P_{N+1}-P_N\|+\|Q_{N+1}-Q_N\|\bigr)}\\
	&\le 2\|J_{P_N,Q_N}^{-1}\|
	\le \alpha;
\end{aligned}
\] hence, \eqref{thepk1-2026-1} holds for $k=N$.
Noting by \eqref{260729-1},
\eqref{q1.7hou} and  the triangle inequality, we further deduce that
$$\begin{aligned}{\rm d}_{\Xi({\bf c}^{\ast})}(P_{N+1},Q_{N+1})  &\le\|P_{N+1}-P_N\|+\|Q_{N+1}-Q_N\|+{\rm d}_{\Xi({\bf c}^{\ast})}(P_{N},Q_{N})\\&\le [q\gamma+(1+L){\gamma_1}]\delta\le r,\end{aligned}$$
where the last inequality holds by   \eqref{etaeps}. Then, \eqref{mainlemmafadd}
and \eqref{mainlemmafpq} in Lemma \ref{estdklinear7} hold for $k=N$, which implies
that
\eqref{mainlemmafadd-wa2} holds for $k=N$.
Thus,  \eqref{thepka} for $k=N$ follows because
\begin{equation*}
2\gamma{\rm d}^\beta_{W^*}({\bf c}_N,P_{N},Q_{N})\le2\gamma q^\beta\delta^\beta\le\frac14\delta
\end{equation*} due to \eqref{q1.7hou-wa3} and the definition  of $\delta$ in \eqref{etaeps}.

Assume that $\{({\bf c}_{k},P_k,Q_k)\}_{k=N}^{l}$ (with $N<l\le N+K$) is  generated and that \eqref{thepk1-2026-1}--\eqref{thepka}, and \eqref{thepk1} hold for all $N\le k\le l-1$.
Then,  one has  from \eqref{thepka} (for $k=l-1$) and \eqref{etaeps} that $   {\rm d}_{W^*}({\bf c}_{l},P_{l},Q_{l})\le\delta\le r.$
This, together with \eqref{thepk1-2026-1} (for $k=l-1$), gives that \eqref{q1.7bef} holds for $k=l$,  and so Lemma \ref{estdklinear7}  is applicable for $k=l$. Hence,   \eqref{mainlemma4-thm3.1} holds  for $k=l$.
Combining this  with the inductive assumptions yields 
\begin{equation*}\|P_{l+1}-P_l\|+\|Q_{l+1}-Q_l\|\le  \gamma {\rm d}_{W^*}({\bf c}_l, P_{l},Q_{l}) \le   \gamma\delta\Big(\frac12\Big)^{\beta^{l-N}},\label{260729-2}\end{equation*}
which implies that  \eqref{thepk1} holds for $k=l$ as $q\ge1$. Thus, it follows inductively from \eqref{thepk1} (for $k=N,\cdots,l$) that
\begin{equation*}
\|P_{l+1}-P_N\|+\|Q_{l+1}-Q_N\| \le    \sum\limits_{j=N}^{l}(\|P_{j+1}-P_j\|+\|Q_{j+1}-Q_j\|)\le\sum\limits_{j=0}^{l-N} q\gamma \delta\Big(\frac12\Big)^{\beta^{j}}\le  qp\gamma\delta
\end{equation*} (noting that $ \beta^{j} \ge \beta(\beta-1){j}+\beta(2-\beta) $).
Then, following the lines of arguments   for proving \eqref{thepk1-2026-1}, \eqref{mainlemmafadd-wa2} and
\eqref{thepka} for  $k=N$, one   verifies  that they also hold  for  $k=l$. The proof is complete.
\end{proof}

Recall that $\Lambda $ is the  solution set of  problem \eqref{ISVP-1}.
Now we are ready to prove Theorem \ref{theorem-2024}. \\

\noindent{\it  Proof of Theorem \ref{theorem-2024}.}
Let $\alpha:=4\|J_{P^*,Q^*}^{-1}\|$, and let $r, \gamma$, and  $\delta\in(0,\frac{r}2]$   be the constants determined in Lemma  \ref{local3.2}   such that the properties stated there are satisfied.  Write $$ {\hat r}:=\min\left\{ \delta,\;\frac{1}{2n\alpha\max\limits_j\|A_{j}\|},\;\frac12\left(\frac1{2\gamma}\right)^{\frac1{\beta-1}}\right\}$$ and 
$$\Theta:=\min\left\{1,\; {\hat r},\; \frac1\gamma,\; \left(\frac{{\xi}}{4\gamma^2\|\Sigma^*\|_2+\gamma}\right)^\frac{1}{\beta-1}\right\}.$$
Set $\Omega^*:=({\bf c}^*, P^*, Q^*)$.
Let  $\{ \Omega_{k_i} \}$ be a subsequence of   $\{ \Omega_k \}$ such that  $\lim\limits_{i\to\infty} \Omega_{k_i}= \Omega^*$.
Then, $  \lim\limits_{i\rightarrow \infty}  \Phi_{\Omega_{k_i}}(0,0,0)=\Phi_{\Omega^*}(0,0,0)=0  $     and so  there exists  $N_1\in\IN$ such that for each $   i\ge N_1$,
\begin{equation}\label{xkfk-1}
{\rm d}_{W^*}({\bf c}_{k_i},P_{k_i},Q_{k_i})\le  {{\hat r}}\quad\mbox{and}\quad \Phi_{\Omega_{k_i}}(0,0,0)<\Theta
\end{equation} and \begin{equation}\label{260730}\|P_{k_i}-P^*\|+\|Q_{k_i}-Q^*\|\le{{\hat r}}\le \frac{1}{2n\alpha\max\limits_j\|A_{j}\|}\le \frac{1}{2n\|J_{P^*,Q^*}^{-1}\|\max\limits_j\|A_{j}\|} \end{equation} (noting that $(P^*,Q^*)\in \Xi(\mathbf{c}^*)$). Set $N:=k_{N_1}$.   
Thus, by  \eqref{260730},  Lemma \ref{addle} (i) (with $(P_{N},Q_{N})$, $(P^*,Q^*)$ in place of $(P, Q)$ $(\bar{P},\bar{Q})$) is applicable to concluding that
$J_{P_N,Q_N}$ is nonsingular and
\begin{equation}
\|J_{P_N,Q_N}^{-1}\|\le\frac{\|J_{P^*,Q^*}^{-1}\|}{1-   n \|J_{P^*,Q^*}^{-1}\|\max\limits_j \| A_{j}\|(\|P_N-P^*\|+\|Q_N-Q^*\|)}
\le2\|J_{P^*,Q^*}^{-1}\| \le\frac\alpha2.
\label{invers}\end{equation}
Thus, thanks to \eqref{xkfk-1}, \eqref{q1.7bef} holds for $k=N$  and so we apply Lemma  \ref{estdklinear7}      to conclude
\begin{equation}\|X_{N}\|+\|Y_{N}\|\le\gamma\|A({\bf c}_{N})-P_N\Sigma^*Q_N^T\| \label{mu-2025-3-han1} \end{equation}
and \begin{equation*} \| A(\mathbf{c}_{N}+{\bf d}_N)-P_N\Gamma({X_N})\Sigma^*(Q_N\Gamma({Y_N}))^T\| \le  \gamma \|A({\bf c}_{N})-P_N\Sigma^*Q_N^T\|^\beta.  \end{equation*}
Note by   the last  inequality in \eqref{xkfk-1} that \begin{equation}\|A({\bf c}_{N})-P_N\Sigma^*Q_N^T\|=\Phi_{\Omega_{N}}(0,0,0)<\Theta
\le\min\left\{1,\frac1\gamma\right\}.\label{mu-2025-3-han1-wang618} \end{equation}  Hence, one has from \eqref{mu-2025-3-han1}  that
\begin{equation}  \|X_{N}\|+\|Y_{N}\|<1.\label{mu-2025-3-han1-hk-1}  \end{equation}
Then, applying \eqref{ineq-2025-03} (with ${\bf c}_{N}+{\bf d}_N, P_N, Q_N, X_N, Y_N$ in place of  ${\bf c}, P, Q, X, Y$), we  obtain \begin{align*}
	\Phi_{\Omega_N}(\mathbf d_N,X_N,Y_N)
	&\le \big\| A(\mathbf c_N+\mathbf d_N)-P_N\Gamma(X_N)\Sigma^*(Q_N\Gamma(Y_N))^T\big\| \\
	&\quad +4\|\Sigma^*\|_2(\|X_N\|+\|Y_N\|)^2.
\end{align*} 
This, together with \eqref{mu-2025-3-han1}-\eqref{mu-2025-3-han1-wang618},      implies that
\begin{equation}\begin{array}{ll}\Phi_{\Omega_N}(\mathbf{d}_{N},X_N,Y_N)   \le  (4\gamma^2\|\Sigma^*\|_2+\gamma)\Phi_{\Omega_{N}}(0,0,0)^\beta
\le{\xi}\Phi_{\Omega_{N}}(0,0,0), \end{array}\label{eq-2024-10-1}\end{equation} where the last inequality holds by   the second inequality   in \eqref{xkfk-1} and the definition of $\Theta$.
%
%
Combining this with \eqref{mu-2025-3-han1-hk-1} yields that  \eqref{condition}  holds for   $k= N$.  
Note by \eqref{xkfk-1} and \eqref{invers} that \eqref{uovoini11} holds and so Lemma  \ref{local3.2} (for $K=0$) is applicable. Hence, it
follows from \eqref{thepk1-2026-1} and \eqref{thepka} (for $k=N$) that
$$   \|J_{P_{N+1},Q_{N+1}}^{-1}\|\le \alpha\;\; \mbox{and}\;\; {\rm d}_{W^*}({\bf c}_{N+1},P_{N+1},Q_{N+1})\le \delta\le r.  $$
Thus,
noting that  the sequence $\{\Phi_{\Omega_{k}}(0,0,0)\}$ is monotonically
decreasing by Lemma \ref{remark-2024}, and following the lines of arguments   for proving     \eqref{mu-2025-3-han1-hk-1} and  \eqref{eq-2024-10-1}, one verifies  that  they  also hold with $ N+1$ in place of $N$ and so \eqref{condition} holds for  $N\le k\le N+1$.
Consequently,    by mathematical induction, we conclude that \eqref{condition} holds for all $k\ge  N$.
Hence, we apply Lemma  \ref{local3.2} to conclude that  the inequalities   \eqref{mainlemma4-thm3.1}-\eqref{thepka} hold for all $k\ge N$.
Set $$ \|({\bf c}_{k+1},P_{k+1},Q_{k+1})-({\bf c}_{k},P_k,Q_k)\|:=\|{\bf c}_{k+1}-{\bf c}_{k}\|+\|P_{k+1}-P_k\|+\|Q_{k+1}-Q_k\| $$ for each $k\ge N$. Note by the first   inequality   in \eqref{xkfk-1} and the definition of $\hat r$ that  $ {\rm d}_{W^*}({\bf c}_N,P_N,Q_N) \le \left(\frac1{2\gamma}\right)^{\frac1{\beta-1}}$.
This, together with   \eqref{mainlemma4-thm3.1} and \eqref{mainlemmafadd-wa2}, implies  that \cite[Proposition A]{Hu2023} is applicable (with $\{({\bf c}_{k},P_k,Q_k)\}$, $ 2\gamma, \beta, W^*$ in place of $\{x_k\}, c, q, X^*$) to concluding that
the sequence $\{(\mathbf{c}_k,P_k,Q_k)\}$ converges   to    $(\mathbf{c}^{\ast},P^*,Q^*)$  at order $\beta$ (in quotient). Furthermore, it follows from \eqref{thepka}
that $\{ \mathbf{c}_k \}$ converges to $\mathbf{c}^{\ast}$ at order $\beta$ (in root).
The proof is complete.$\qed$

				\bigskip

				\noindent{\it  Proof of Corollary \ref{co22}.}   By Theorem \ref{prop1-2024}, one has that
				$ (\mathbf{c}^{*},P^*,Q^*)$ is a stationary point  of problem \eqref{ISVP-1}.
				Then, it follows from the assumptions and   Proposition \ref{prop4} that
				$ (\mathbf{c}^{*},P^*,Q^*)\in\Lambda$.
				Hence, Theorem \ref{theorem-2024}
				is applicable and the conclusion follows.
				$\qed$

\section{Numerical examples}

In this section, we present two numerical experiments to illustrate the convergence performance of Algorithm 2. 
For comparison,  \cite[Algorithm II]{bai2012IP}  is also tested in Example  \ref{examp3}. All  numerical experiments
are implemented in MATLAB R2022b  and the hardware environment is  Apple M2  with 8-core CPU, 8-core GPU, and 16GB of RAM.

The parameter configurations for Algorithm 2 and \cite[Algorithm II]{bai2012IP} are as follows. For Algorithm 2, we set
$\xi=0.9,\; \eta=1e-4,\; \nu=0.5,\; \mu_1=1e-5,\; \mu_2=1e-4 \;{\rm and}\; \rho=1e-6$
whereas for \cite[Algorithm II]{bai2012IP}, following the notation therein, the parameters are $\lambda=1e-6,\; \rho=0.5,\; {\rm and}\; \eta=1e-6$.  The linear system \eqref{eq-2024-09-06} involved in Algorithm  2 is solved by the  preconditioned conjugate gradient method \cite{Barrett1994} via the MATLAB function  \texttt{pcg}, with the maximum number of iterations set to
$1000$ and the stopping tolerance determined by \eqref{eq-2024-09-12}.
The preconditioner is constructed using the incomplete Cholesky factorization (\texttt{ichol}) with the following options:  \texttt{type} = `ict'; \texttt{droptol} = $1e-3$, \texttt{diagcomp} = $1e-8$ and \texttt{michol} = `on'.
In \cite{bai2012IP}, the  directional derivative-based Newton equation (see \cite[(12)]{bai2012IP} involved in \cite[Algorithm II]{bai2012IP} is solved by the TFQMR method \cite{Barrett1994} using MATLAB function  \texttt{tfqmr}, a linear-system solver.
However, during the iterative procedure, when the matrix $A(\textbf{c}^k)$
has multiple and/or zero singular values,   these equations  become nonlinear. Consequently, we switch to the nonlinear solver \texttt{fsolve} \cite{Powell1968}  for solving the directional derivative equations in \cite[Algorithm II]{bai2012IP}, and the solver parameters are configured as follows:  \texttt{FunctionTolerance} is set to satisfy \cite[(13)]{bai2012IP},  \texttt{StepTolerance} $=1e-12$,  \texttt{MaxIterations} $=1000$,  and \texttt{MaxFunctionEvaluations} $=\max\{1000,\ 50(n+1)\}$. Regarding the initial guesses, at the outer iteration $k=0$, the initial guess for \texttt{pcg} is chosen as $ -J_{P_0,Q_0}^T (J_{P_0,Q_0} \textbf{c}^0 - \boldsymbol{\sigma}^* + \mathbf{b}^0) $, while that for \texttt{fsolve} is set to $-\textbf{w}(\textbf{z}^0)$ (following the notation adopted in \cite{bai2012IP}).  For all subsequent outer iterations $k\ge 1$, the initial guess for each solvers is chosen as the corresponding solution computed in the previous outer iteration.
The stopping criteria of Algorithm  2  and \cite[Algorithm II]{bai2012IP} are listed as follows.

\noindent- Outer iteration: the number of outer iterations is greater than $100$, or the  residual
value
\begin{equation}\label{residul}
	\textit{RES}:=\| A(\textbf{c}^k)-P_k\Sigma^* Q_k \|_F<\delta_0.
\end{equation}
- The line search procedure: the number of  iterations is greater than $50$ or the
corresponding line search condition is satisfied.

\begin{example}\label{examp1}
	Let
	$U:=\left[\bm{u}_1,\ldots,\bm{u}_m\right]\in\mathbb{R}^{m\times m}$
	and
	$V:=\left[\bm{v}_1,\ldots,\bm{v}_n\right]\in\mathbb{R}^{n\times n}$
	be random orthogonal matrices obtained by applying the QR factorization to
	standard Gaussian random matrices in MATLAB. Let
	$\{R_j\}_{j=1}^n\subset\mathbb{R}^{m\times n}$ be random matrices whose entries are
	independently and uniformly distributed on the interval $\left[-1,1\right]$,
	generated by the MATLAB function \texttt{rand}. Let $\bm{c}^{*}\in\mathbb{R}^{n}$
	be chosen with entries uniformly in
	$\left[0.05,0.15\right]$. Consider ISVP \eqref{S} with $\bm{\sigma}^{*}:
	=
	\left(3,\,3,\,\sqrt{3},\,0,\,\ldots,\,0\right)^{T}
	\in\mathbb{R}^{n}$,
	\begin{equation*}
		A_j
		:=
		b_j\bm{u}_j\bm{v}_j^{T}
		+
		\frac{0.05}{n}R_j,
		\qquad 1\leq j \leq n,
	\end{equation*}
	where $b_j=0.1$ for each $1\leq j \leq 3 $ and $b_j=0.2$ for each $ 4\leq j \leq n $,
	and  $A_0:
	=
	U\Sigma^{*}V^{T}
	-
	\sum_{j=1}^{n}c_j^{*}A_j $ with  $\Sigma^* = \textnormal{diag}\left( \bm{\sigma}^{*}\right)$.   Then, it follows that $A\left(\bm{c}^{*}\right)
	=
	A_0+\sum_{j=1}^{n}c_j^{*}A_j
	=
	U\Sigma^{*}V^{T} $ and so  $\textbf{c}^{*}$ is a  solution of   ISVP
	\eqref{S}.
	
\end{example}

We conduct Algorithms 2 with $\beta=1.2,\;1.5,\; 1.8,\; 2.0$ for the following problem sizes: (\rm{a}) $m=100,\ n=50$, (\rm{b}) $m=200,\ n=100$, (\rm{c}) $m=400,\ n=200$, and (\rm{d}) $m=800,\ n=400$. 
To generate the initial guess $\mathbf{c}^0$, we first generate a standard Gaussian random vector $\bm{w}\in\mathbb{R}^{n-3}$
via the MATLAB function \texttt{randn}. The initial guess is then defined as $$\textbf{c}^{0}:
=
\textbf{c}^{*}
+
50\left\|\textbf{c}^{*}\right\|_{\infty}\bm{z},$$ where
$\bm{z}
:=
\frac{1}{\sqrt{10}}
\left(
2,\,
2,\,
1,\,
\frac{\bm{w}}{\left\|\bm{w}\right\|_2}
\right)^{T}$.

\begin{figure}[htbp] 
	\centering 
	
	\begin{subfigure}[b]{0.42\textwidth} 
		\centering
		\includegraphics[width=\linewidth]{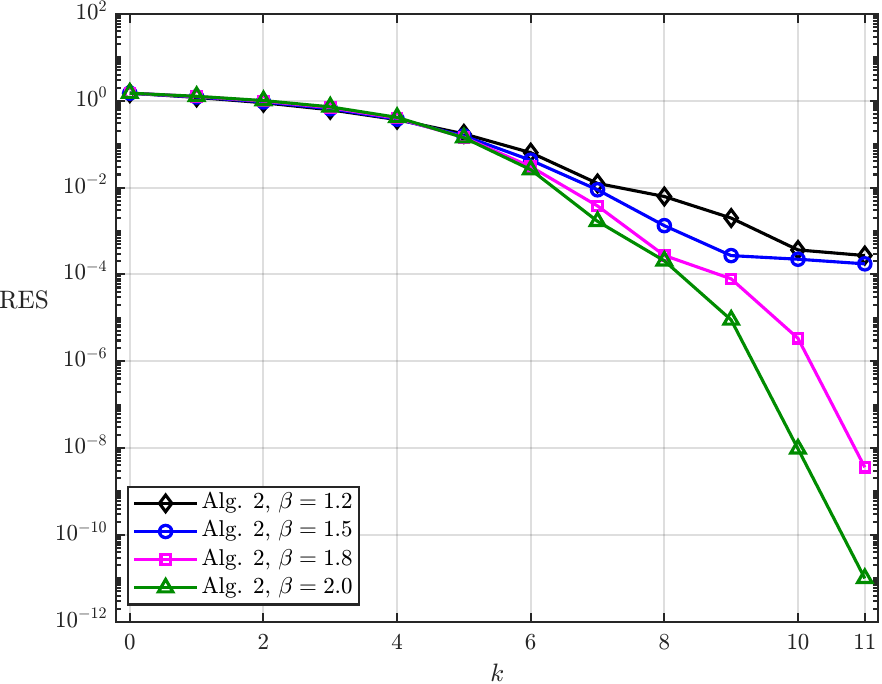} 
		\caption{$m=100,n=50$}
	\end{subfigure}
	\hfill 
	\begin{subfigure}[b]{0.42\textwidth} 
		\centering
		\includegraphics[width=\linewidth]{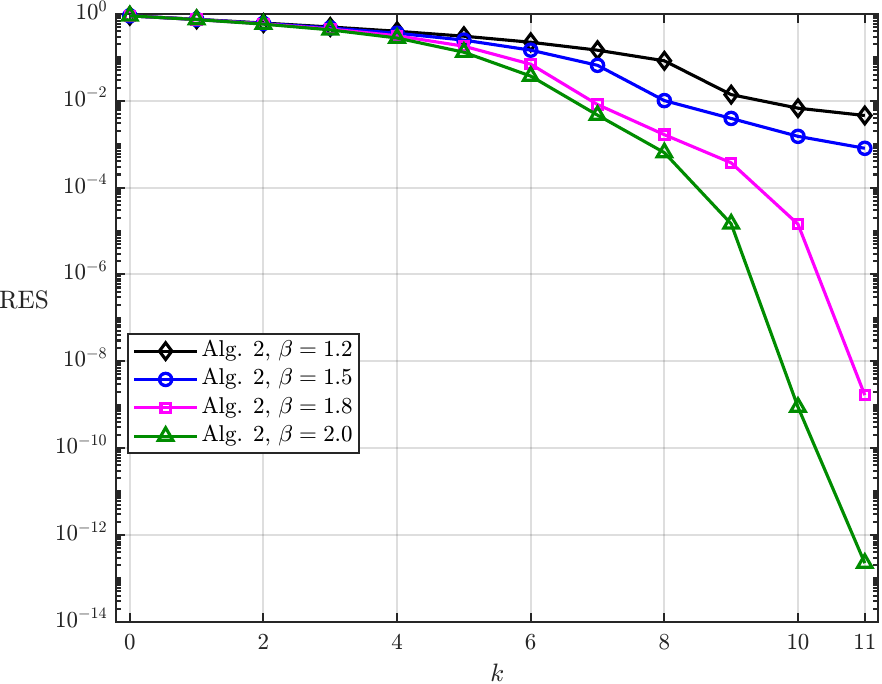}
		\caption{$m=200,n=100$}
	\end{subfigure}
	
	\vspace{1em}
	
	\begin{subfigure}[b]{0.42\textwidth} 
		\centering
		\includegraphics[width=\linewidth]{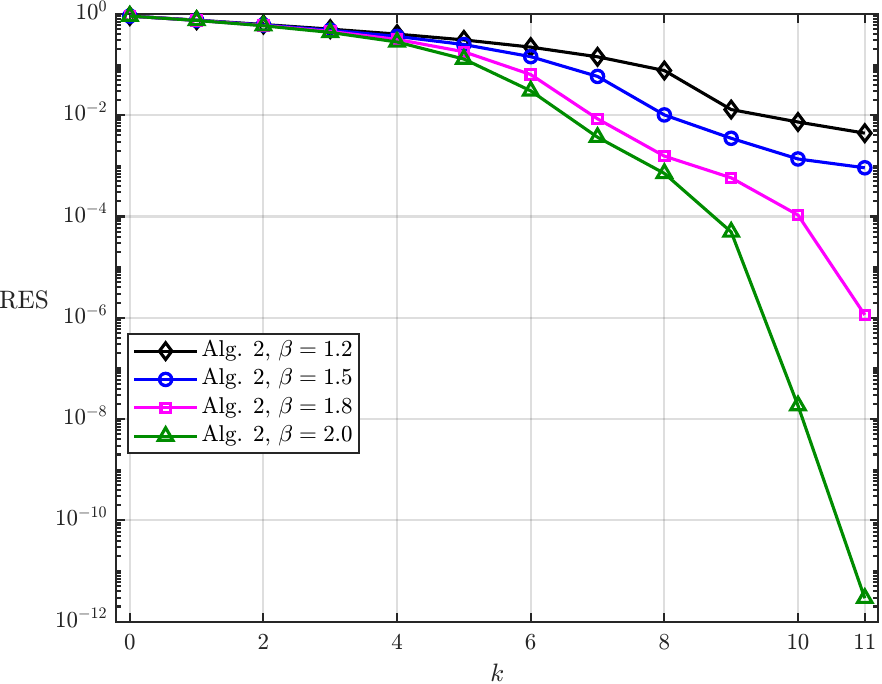}
		\caption{$m=400,n=200$}
	\end{subfigure}
	\hfill 
	\begin{subfigure}[b]{0.42\textwidth} 
		\centering
		\includegraphics[width=\linewidth]{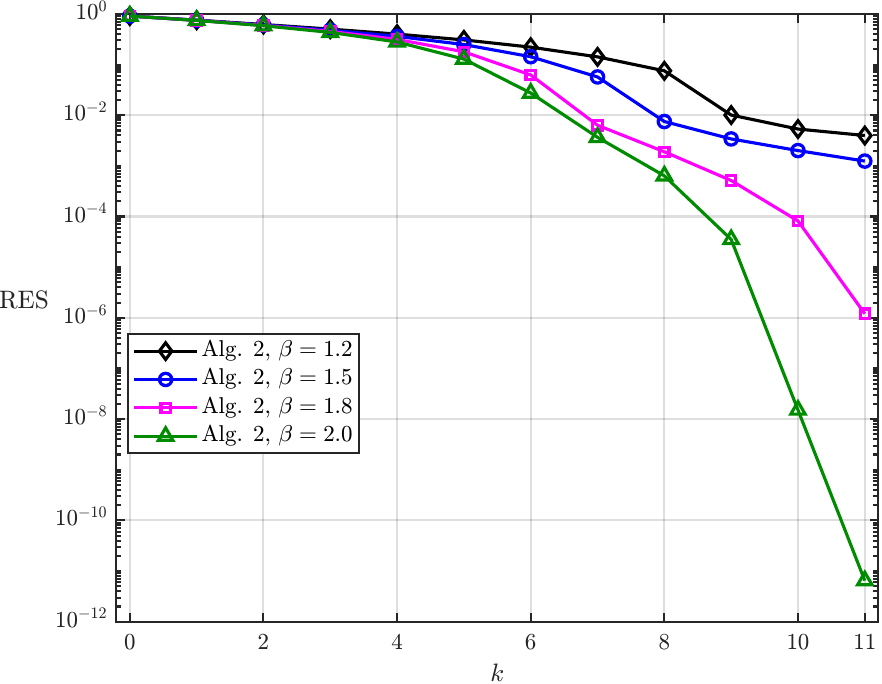}
		\caption{$m=800,n=400$}
	\end{subfigure}
	
	\caption{The values of \textit{RES} versus
		the outer iteration number $k$
	}
	\label{figtime2}
\end{figure}

Table \ref{table_random_cayley_4beta_3eta} presents the residual values \textit{RES} and error values $\textit{ERR}:=\| \textbf{c}^k-\textbf{c}^*\|$ for Algorithm 2,  listing the iterations up to $k=11$.
Figure \ref{figtime2} provides a more visual comparison of the residual \textit{RES} versus
the outer iteration number $k$ for all tested cases.
The numerical results show that  Algorithm 2 converges with each value of $\beta$ in all  cases. Furthermore, superlinear or quadratic convergence is observed in the final stage of the iterations. These observations support the global convergence of Algorithm 2.
Finally, it is also revealed that the larger the value of $\beta$, the better the convergence performance tends to be; in particular, $\beta=1.8$ and $\beta=2.0$
both significantly outperform the cases $\beta=1.2$ and $\beta=1.5$.

\begin{table}[htbp]
	\renewcommand\arraystretch{1.0}
	\centering
	\caption{The values of \textit{RES} and \textit{ERR} for Algorithm 2}
	\label{table_random_cayley_4beta_3eta}
	\begin{adjustbox}{
			max width=\dimexpr\textwidth\relax,
			max totalheight=\dimexpr\textheight\relax,
			keepaspectratio
		}
		\begin{tabular}{cccccccccc}
			\toprule
			\multirow{2}{*}{$m\times n$} & \multirow{2}{*}{$k$} & \multicolumn{2}{c}{$\beta=1.2$} & \multicolumn{2}{c}{$\beta=1.5$} & \multicolumn{2}{c}{$\beta=1.8$} & \multicolumn{2}{c}{$\beta=2.0$} \\
			\cmidrule(lr){3-4} \cmidrule(lr){5-6} \cmidrule(lr){7-8} \cmidrule(lr){9-10}
			& &\textit{RES} & \textit{ERR} &\textit{RES} & \textit{ERR} &\textit{RES} & \textit{ERR} &\textit{RES} & \textit{ERR} \\
			\midrule
			$100\times50$ & $0$ & $1.50e+00$ & $7.50e+00$ & $1.50e+00$ & $7.50e+00$ & $1.50e+00$ & $7.50e+00$ & $1.50e+00$ & $7.50e+00$ \\
			& $1$ & $1.20e+00$ & $6.03e+00$ & $1.22e+00$ & $6.17e+00$ & $1.25e+00$ & $6.30e+00$ & $1.27e+00$ & $6.38e+00$ \\
			& $\vdots$ & $\vdots$ & $\vdots$ & $\vdots$ & $\vdots$ & $\vdots$ & $\vdots$ & $\vdots$ & $\vdots$ \\
			& $6$ & $6.37e-02$ & $4.91e-01$ & $4.27e-02$ & $3.22e-01$ & $3.04e-02$ & $2.07e-01$ & $2.58e-02$ & $1.62e-01$ \\
			& $7$ & $1.25e-02$ & $6.12e-02$ & $8.88e-03$ & $4.36e-02$ & $3.77e-03$ & $1.85e-02$ & $1.67e-03$ & $8.20e-03$ \\
			& $8$ & $6.22e-03$ & $3.05e-02$ & $1.33e-03$ & $6.52e-03$ & $2.73e-04$ & $1.34e-03$ & $2.06e-04$ & $1.01e-03$ \\
			& $9$ & $1.99e-03$ & $9.75e-03$ & $2.71e-04$ & $1.33e-03$ & $7.91e-05$ & $3.89e-04$ & $8.94e-06$ & $4.40e-05$ \\
			& $10$ & $3.66e-04$ & $1.80e-03$ & $2.24e-04$ & $1.10e-03$ & $3.37e-06$ & $1.65e-05$ & $9.59e-09$ & $4.71e-08$ \\
			& $11$ & $2.72e-04$ & $1.34e-03$ & $1.75e-04$ & $8.60e-04$ & $3.61e-09$ & $1.77e-08$ & $9.97e-12$ & $4.90e-11$ \\
			& $\vdots$ & $\vdots$ & $\vdots$ & $\vdots$ & $\vdots$ & $\vdots$ & $\vdots$ & $\vdots$ & $\vdots$ \\[0.6em]
			$200\times100$ & $0$ & $9.04e-01$ & $7.50e+00$ & $9.04e-01$ & $7.50e+00$ & $9.04e-01$ & $7.50e+00$ & $9.04e-01$ & $7.50e+00$ \\
			& $1$ & $7.50e-01$ & $6.51e+00$ & $7.46e-01$ & $6.48e+00$ & $7.42e-01$ & $6.46e+00$ & $7.40e-01$ & $6.44e+00$ \\
			& $\vdots$ & $\vdots$ & $\vdots$ & $\vdots$ & $\vdots$ & $\vdots$ & $\vdots$ & $\vdots$ & $\vdots$ \\
			& $6$ & $2.22e-01$ & $2.02e+00$ & $1.46e-01$ & $1.29e+00$ & $6.95e-02$ & $5.54e-01$ & $3.69e-02$ & $2.34e-01$ \\
			& $7$ & $1.46e-01$ & $1.28e+00$ & $6.55e-02$ & $5.09e-01$ & $8.17e-03$ & $4.00e-02$ & $4.66e-03$ & $2.29e-02$ \\
			& $8$ & $8.32e-02$ & $6.76e-01$ & $1.01e-02$ & $4.94e-02$ & $1.65e-03$ & $8.11e-03$ & $6.38e-04$ & $3.13e-03$ \\
			& $9$ & $1.38e-02$ & $6.79e-02$ & $3.91e-03$ & $1.92e-02$ & $3.72e-04$ & $1.82e-03$ & $1.46e-05$ & $7.17e-05$ \\
			& $10$ & $6.74e-03$ & $3.30e-02$ & $1.51e-03$ & $7.43e-03$ & $1.44e-05$ & $7.04e-05$ & $8.79e-10$ & $4.31e-09$ \\
			& $11$ & $4.57e-03$ & $2.24e-02$ & $8.03e-04$ & $3.94e-03$ & $1.65e-09$ & $8.11e-09$ & $2.24e-13$ & $1.09e-12$ \\
			& $\vdots$ & $\vdots$ & $\vdots$ & $\vdots$ & $\vdots$ & $\vdots$ & $\vdots$ & $\vdots$ & $\vdots$ \\[0.6em]
			$400\times200$ & $0$ & $9.07e-01$ & $7.50e+00$ & $9.07e-01$ & $7.50e+00$ & $9.07e-01$ & $7.50e+00$ & $9.07e-01$ & $7.50e+00$ \\
			& $1$ & $7.52e-01$ & $6.50e+00$ & $7.49e-01$ & $6.48e+00$ & $7.45e-01$ & $6.46e+00$ & $7.43e-01$ & $6.44e+00$ \\
			& $\vdots$ & $\vdots$ & $\vdots$ & $\vdots$ & $\vdots$ & $\vdots$ & $\vdots$ & $\vdots$ & $\vdots$ \\
			& $6$ & $2.21e-01$ & $2.00e+00$ & $1.43e-01$ & $1.27e+00$ & $6.36e-02$ & $5.29e-01$ & $3.03e-02$ & $2.04e-01$ \\
			& $7$ & $1.42e-01$ & $1.26e+00$ & $5.83e-02$ & $4.75e-01$ & $8.47e-03$ & $4.15e-02$ & $3.68e-03$ & $1.80e-02$ \\
			& $8$ & $7.63e-02$ & $6.41e-01$ & $1.01e-02$ & $4.97e-02$ & $1.56e-03$ & $7.63e-03$ & $7.10e-04$ & $3.49e-03$ \\
			& $9$ & $1.29e-02$ & $6.35e-02$ & $3.50e-03$ & $1.72e-02$ & $5.81e-04$ & $2.85e-03$ & $4.96e-05$ & $2.44e-04$ \\
			& $10$ & $7.34e-03$ & $3.60e-02$ & $1.37e-03$ & $6.71e-03$ & $1.07e-04$ & $5.25e-04$ & $1.85e-08$ & $9.08e-08$ \\
			& $11$ & $4.42e-03$ & $2.16e-02$ & $9.17e-04$ & $4.50e-03$ & $1.14e-06$ & $5.61e-06$ & $2.91e-12$ & $1.43e-11$ \\
			& $\vdots$ & $\vdots$ & $\vdots$ & $\vdots$ & $\vdots$ & $\vdots$ & $\vdots$ & $\vdots$ & $\vdots$ \\[0.6em]
			$800\times400$ & $0$ & $9.07e-01$ & $7.50e+00$ & $9.07e-01$ & $7.50e+00$ & $9.07e-01$ & $7.50e+00$ & $9.07e-01$ & $7.50e+00$ \\
			& $1$ & $7.53e-01$ & $6.50e+00$ & $7.49e-01$ & $6.48e+00$ & $7.46e-01$ & $6.45e+00$ & $7.43e-01$ & $6.44e+00$ \\
			& $\vdots$ & $\vdots$ & $\vdots$ & $\vdots$ & $\vdots$ & $\vdots$ & $\vdots$ & $\vdots$ & $\vdots$ \\
			& $6$ & $2.21e-01$ & $2.00e+00$ & $1.43e-01$ & $1.27e+00$ & $6.24e-02$ & $5.25e-01$ & $2.74e-02$ & $1.93e-01$ \\
			& $7$ & $1.42e-01$ & $1.26e+00$ & $5.70e-02$ & $4.70e-01$ & $6.33e-03$ & $3.11e-02$ & $3.66e-03$ & $1.80e-02$ \\
			& $8$ & $7.53e-02$ & $6.36e-01$ & $7.51e-03$ & $3.68e-02$ & $1.90e-03$ & $9.30e-03$ & $6.35e-04$ & $3.11e-03$ \\
			& $9$ & $1.01e-02$ & $4.95e-02$ & $3.40e-03$ & $1.67e-02$ & $5.14e-04$ & $2.52e-03$ & $3.53e-05$ & $1.73e-04$ \\
			& $10$ & $5.33e-03$ & $2.62e-02$ & $2.00e-03$ & $9.82e-03$ & $8.19e-05$ & $4.01e-04$ & $1.51e-08$ & $7.42e-08$ \\
			& $11$ & $3.97e-03$ & $1.95e-02$ & $1.24e-03$ & $6.09e-03$ & $1.21e-06$ & $5.91e-06$ & $6.48e-12$ & $3.17e-11$ \\
			& $\vdots$ & $\vdots$ & $\vdots$ & $\vdots$ & $\vdots$ & $\vdots$ & $\vdots$ & $\vdots$ & $\vdots$ \\
			\bottomrule
		\end{tabular}
	\end{adjustbox}
\end{table}

Below, we give an example,
in contrast to the above one,    where the solution of the ISVP   is    unknown. The numerical tests presented below illustrate that,    with an arbitrary initial guess, our algorithm still works well. For comparison, \cite[Algorithm II]{bai2012IP} is also tested in this example.

\begin{example}\label{examp3} Consider ISVP \eqref{S} with $\bm{\sigma}^*: = \left(2,\; 2, \sqrt{2},\; 0,\; \cdots,\; 0\right)^T\in\mathbb{R}^{n}$ and
	$\left\{A_l\right\}_{l=0}^n$  given by
	\begin{equation*}
		[A_0]_{ij}:=
		\begin{cases}
			1,
			& i=j=1; \\[1mm]
			\sqrt{2}-1,
			& 2\le  i=j\le3; \\[1mm]
			-1,
			& 4\le i=j\le n; \\[1mm]
			-\dfrac{1}{2},
			& 1\le i\ne j\le n; \\[2mm]
			0,
			& \textit{otherwise},
		\end{cases}\quad
		[A_n]_{ij}:=
		\begin{cases}
			\frac{1}{n-1}, & 1 \le i \le n-1,\;1 \le j \le n; \\
			1, & i = j = n; \\
			0, & \textit{otherwise},
		\end{cases}
	\end{equation*}
	and
	\begin{equation*}
		[A_l]_{ij}: =
		\begin{cases}
			0, & i = l,\ j \ne i\ \text{or}\ n+1\leq i \le m,\ 1\leq j\leq n; \\
			1, & i = j = l; \\
			\frac{1}{n-1}, & \textit{otherwise},
		\end{cases}
	\end{equation*}
	for all $1\leq l \leq n-1$.
\end{example}

We  consider the following problem sizes: (\rm{a}) $m=10,\ n=5$; (\rm{b}) $m=50,\ n=25$; (\rm{c}) $m=900,\ n=450$;  (\rm{d}) $m=1800,\ n=900$.
For each of the four cases, 100 independent runs are performed.
Moreover, all initial points $\textbf{c}^0$ and  $\varepsilon^0$ (using the notation of \cite{bai2012IP}) for \cite[Algorithm II]{bai2012IP} are generated by the MATLAB function \texttt{rand}. The tolerance parameter involved in \eqref{residul}  is set to $\delta_0:=5e-7$ for all cases, and
a test is counted as successful if \eqref{residul} is satisfied
within $100$ iterations.

Table 	\ref{table:transposed_fin} illustrates the following quantities  averaged over all successful tests (evaluated at termination, or at $k=100$ if the algorithm does not converge): the percentage of successful runs (\textit{SUC}),
the  CPU time in seconds (\textit{TIM}),
the  final value of \textit{RES} (\textit{ARES}).
Several observations are shown in Table \ref{table:transposed_fin}:
\begin{itemize}
	\item [\rm(i)] Compared to \cite[Algorithm II]{bai2012IP}, Algorithm~2 requires significantly less CPU time across all test cases, and this advantage becomes increasingly evident  as the problem size grows. For example, in the largest case (d), Algorithm 2 takes only about \(0.76\)--\(2.70\) seconds on average, whereas \cite[Algorithm II]{bai2012IP} requires \(1.47\times 10^{3}\) seconds. This clearly indicates that Algorithm 2 is significantly more efficient;
	\item [\rm(ii)]In terms of successful tests, Algorithm 2 achieves high success rates for each value of $\beta$ in all cases (90.00\% for case (a), 77.00\%--78.00\% for case (b), and 52.00\%--62.00\% for cases (c) and (d)). In contrast, \cite[Algorithm II]{bai2012IP} exhibits a clear degradation: it succeeds in only 58.00\% of runs for case (a), 57.00\% for case (b), and merely 3.00\% and 4.00\% for cases (c) and (d).
\end{itemize}
In short, these observations confirm that Algorithm~2 outperforms \cite[Algorithm~II]{bai2012IP} in terms of success rate and computational cost, especially as the problem scale grows.

\begin{table}[h]
	\renewcommand{\arraystretch}{1.2}
	\centering
	\caption{The values of \textit{SUC}, \textit{TIM}, and \textit{ARES} for Algorithm 2 and \cite[Algorithm II]{bai2012IP} }
	\label{table:transposed_fin}
	\begin{tabular}{l l c c c c}
		\toprule
		$m\times n$ & Algorithm & $\beta$ & \textit{SUC} & \textit{TIM} & \textit{ARES} \\
		\midrule
		\multirow{4}{*}{$10\times5$} & \multirow{3}{*}{Algorithm 2} & $1.5$ & $90.00\%$ & $2.79e-03$ & $3.72e-09$ \\
		&  & $1.8$ & $90.00\%$ & $1.90e-03$ & $3.50e-09$ \\
		&  & $2.0$ & $90.00\%$ & $1.42e-03$ & $3.50e-09$ \\
		& \cite[Algorithm II]{bai2012IP} & $-$ & $58.00\%$ & $5.65e-03$ & $1.63e-08$ \\
		\midrule
		\addlinespace[4pt]
		\multirow{4}{*}{$50\times25$} & \multirow{3}{*}{Algorithm 2} & $1.5$ & $77.00\%$ & $6.45e-03$ & $7.05e-09$ \\
		&  & $1.8$ & $78.00\%$ & $3.76e-03$ & $7.73e-09$ \\
		&  & $2.0$ & $78.00\%$ & $3.39e-03$ & $6.87e-09$ \\
		& \cite[Algorithm II]{bai2012IP} & $-$ & $57.00\%$ & $2.53e-02$ & $6.13e-09$ \\
		\midrule
		\addlinespace[4pt]
		\multirow{4}{*}{$900\times450$} & \multirow{3}{*}{Algorithm 2} & $1.5$ & $58.00\%$ & $8.56e-01$ & $1.71e-08$ \\
		&  & $1.8$ & $62.00\%$ & $5.63e-01$ & $1.46e-08$ \\
		&  & $2.0$ & $58.00\%$ & $2.29e-01$ & $9.01e-09$ \\
		& \cite[Algorithm II]{bai2012IP} & $-$ & $3.00\%$ & $2.02e+00$ & $5.63e-08$ \\
		\midrule
		\addlinespace[4pt]
		\multirow{4}{*}{$1800\times900$} & \multirow{3}{*}{Algorithm 2} & $1.5$ & $57.00\%$ & $2.70e+00$ & $1.87e-07$ \\
		&  & $1.8$ & $52.00\%$ & $8.22e-01$ & $1.10e-07$ \\
		&  & $2.0$ & $53.00\%$ & $7.60e-01$ & $9.76e-08$ \\
		& \cite[Algorithm II]{bai2012IP} & $-$ & $4.00\%$ & $1.47e+03$ & $3.06e-08$ \\
		\bottomrule
	\end{tabular}
\end{table}

\newpage

\bibliographystyle{siamplain}
\bibliography{references}

\end{document}